\documentclass[a4paper,oneside, reqno, 11pt]{amsart}
\usepackage{mathrsfs}
\usepackage{amsfonts}
\usepackage{amssymb}
\usepackage{amsxtra}
\usepackage{dsfont}
\usepackage{amsthm}
\usepackage[colorlinks=true,linkcolor=blue]{hyperref}%
\usepackage[T1]{fontenc}
\usepackage[utf8]{inputenc}
\usepackage[english]{babel}
\usepackage{amsmath} 
\usepackage{bm}
\usepackage{graphicx}
\usepackage{hyperref}
\usepackage{color}
\usepackage{relsize}
\usepackage{cancel}

\usepackage{hyperref}
\usepackage{stmaryrd}
\usepackage{listings}

\usepackage{enumitem}

\numberwithin{equation}{section}
\usepackage{url}
\newtheorem{Thm}{Theorem}[section]

\newtheorem{Cor}[Thm]{Corollary}
\newtheorem{Lem}[Thm]{Lemma}

\newtheorem{Prop}[Thm]{Proposition}
\theoremstyle{definition}
\newtheorem{Rem}[Thm]{Remark}      
\theoremstyle{definition}
\newtheorem{Defn}[Thm]{Definition}
\newtheorem{Ex}[Thm]{Example}
\newtheorem{Fact}[Thm]{Fact}
\theoremstyle{definition}
\newtheorem*{Prob*}{Problem}
      
\theoremstyle{definition}

\newcommand{\E}{\mathop{\mathbb{E}}}

\newcommand{\Z}{\mathbb{Z}}
\newcommand{\R}{\mathbb{R}}
\newcommand{\C}{\mathbb{C}}

\DeclareMathOperator{\Id}{Id}

\definecolor{orange}{rgb}{1,0.5,0}

\title[Dimension-free bounds for Hardy--Littlewood maximal functions]{Dimension-free bounds for Hardy--Littlewood maximal functions over unconditional convex bodies}

\author{Mariusz Mirek}
\address{Mariusz Mirek \\
  Department of Mathematics\\
  Rutgers University\\
Piscataway, NJ 08854\\ USA \&
	Instytut Matematyczny\\
	Uniwersytet Wrocławski\\
	Plac Grun\-waldzki 2\\
	50-384 Wrocław\\
	Poland}
\email{mariusz.mirek@rutgers.edu}

\author{Jakub Niksi\'nski}
\address{ Jakub Niksiński \\ Department of Mathematics, Rutgers University, Piscataway, NJ 08854, USA
}
\email{jakub.niksinski.math@gmail.com}

\author{Tomasz Z. Szarek}
\address{ Tomasz Z. Szarek\\
Department of Mathematics \\
University of Georgia \\
Athens, GA 30602 \\ 
USA  \&
Instytut Matematyczny\\
Uniwersytet Wrocławski\\
Plac Grun\-waldzki 2\\
50-384 Wrocław\\
Poland}
\email{tzszarek@uga.edu}

\author{B{\l}a{\.z}ej Wr{\'o}bel}
\address{ B{\l}a{\.z}ej Wr{\'o}bel \\
	Instytut Matematyczny Polskiej Akademii Nauk\\
	Śniadeckich 8\\
	00-656 Warszawa\\
	Poland \& Instytut Matematyczny\\
	Uniwersytet Wrocławski\\
	Plac Grun\-waldzki 2\\
	50-384 Wrocław\\
	Poland}
\email{bwrobel@impan.pl}


\thanks{Mariusz Mirek was supported by the NSF CAREER grant
DMS-2236493.  Jakub Niksiński was supported by the NSF CAREER grant
DMS-2236493 and National Science Center Poland, grant Sonata Bis
2022/46/E/ST1/00036. Tomasz Z.\ Szarek was supported by
the Simons Foundation grant SFI-MPS-TSM-00013714. Tomasz Z.\ Szarek and B{\l}a{\.z}ej Wr\'obel were supported by the
National Science Center Poland, grant Sonata Bis 2022/46/E/ST1/00036.
This research was funded in whole or in part by National Science
Centre, Poland, grant Sonata Bis 2022/46/E/ST1/00036.}
 
\begin{document}

\maketitle
\begin{abstract}
We prove that the Hardy--Littlewood maximal functions associated with
averaging operators over unconditional convex bodies, that is, convex bodies
invariant under coordinatewise sign changes, are bounded on
$L^p(\mathbb{R}^d)$ for every $p\in(1,\infty)$, with bounds uniform in both
the convex body and the dimension. This resolves Stein's question
from the 1980s for the class of unconditional convex bodies.
The key mechanism behind our proof is that unconditional convex bodies
exhibit enough coordinate product structure to establish new estimates
for the corresponding Fourier multipliers. These estimates, combined
with a new boundary square-function inequality, allow us to extend
Bourgain's approach for cubes to this more general setting.
\end{abstract}

\section{Introduction}
\label{sec: intro}
\subsection{Statement of the main results}
Throughout the paper, we assume that $G\subseteq\mathbb R^d$ is a
symmetric \emph{convex body}, that is, a nonempty, compact, convex set
with nonempty interior satisfying $G=-G$. The associated Hardy--Littlewood averaging operators over $G$ are defined, for every $f\in L^1(\mathbb R^d)$, $x\in\mathbb R^d$, and $t>0$, by
\begin{align}
\label{eq:36}
M_t^G f(x):=\frac{1}{\lambda_d(G)}\int_G f(x-ty)\,dy,
\end{align}
where $\lambda_d(G)$ denotes the $d$-dimensional Lebesgue measure of $G$.

The corresponding maximal function is defined by
\begin{align}
\label{eq:37}
M_*^G f(x):=\sup_{t>0}|M_t^G f(x)|.
\end{align}

From now on, unless otherwise stated, we will additionally assume that $G$ is \emph{unconditional}, meaning that for every $x=(x_1,\ldots,x_d)\in G$ and every $\varepsilon=(\varepsilon_1,\ldots,\varepsilon_d)\in\{-1,1\}^d$, we have
\[
\varepsilon\odot x\in G,
\]
where $\varepsilon\odot x:=(\varepsilon_1x_1,\ldots,\varepsilon_dx_d)$ denotes the Hadamard (coordinatewise) product of the vectors $\varepsilon$ and $x$.
It follows immediately from the definition that unconditionality implies symmetry $G=-G$. The collection of all
unconditional convex bodies in $\mathbb R^d$ will be denoted by
$\mathfrak U_{\rm CB}^d$.  

The main result of the paper is the following dimension-free theorem.
\begin{Thm}
\label{thm: main conv bod}
For each $p\in (1,\infty)$ there exists a constant $C_p>0$ such that
\begin{align}
\label{eq:39}
\sup_{d\in\mathbb Z_+}\sup_{G\in \mathfrak U_{\rm CB}^d}\|M_*^G\|_{L^p(\R^d)\to L^p(\R^d)}\le C_p.
\end{align}
\end{Thm}

Theorem \ref{thm: main conv bod} answers Stein's question \cite[Problem (c), p.~203]{Stein87} in the affirmative for the class of all unconditional convex bodies in $\mathbb R^d$. Stein's question originates in earlier works by Stein \cite{Stein, SteinZygmund}, as well as in the work of Stein and Str\"omberg \cite[Problem (2), p.~259]{SteinStromberg}. In the latter paper, the question was formulated rather vaguely, in contrast to the more precise formulation given in \cite[Problem (c), p.~203]{Stein87}.    In the next subsection, we provide several examples of unconditional convex bodies to illustrate that the class $\mathfrak U_{\rm CB}^d$ is quite broad and contains essentially all standard examples of convex bodies naturally arising in harmonic analysis.

Before illustrating examples of unconditional convex bodies, we
discuss an immediate extension of Theorem \ref{thm: main conv bod} to
maximal operators associated with convolutions by the so-called
unconditional log-concave probability measures.  Recall that a
probability measure $\mu$ on $\mathbb R^d$ is called
\emph{log-concave} if, for every pair of nonempty compact sets
$A,B\subseteq\mathbb R^d$ and every $\theta\in(0,1)$, we have
\[
\mu((1-\theta)A+\theta B)
\ge
\mu(A)^{1-\theta}\mu(B)^\theta.
\]
Additionally, a probability measure $\mu$ on
$\mathbb R^d$ is called \emph{unconditional} if
\[
\mu(\varepsilon \odot  A)=\mu(A)
\]
for every Borel set $A\subseteq\mathbb R^d$ and every
$\varepsilon=(\varepsilon_1,\ldots,\varepsilon_d) \in\{-1,1\}^d$,
where $\varepsilon \odot A := \{\varepsilon\odot x: x\in A\}$.
The class of all unconditional log-concave probability measures on $\mathbb R^d$ will be denoted by $\mathfrak U_{\rm LM}^d$.

As in \eqref{eq:36} and \eqref{eq:37}, for every $f\in L^1(\mathbb R^d)$,
$x\in\mathbb R^d$, and $t>0$, we consider the
associated Hardy--Littlewood averaging operator
\[
\mathcal M_t^\mu f(x)
:=
\int_{\mathbb R^d}f(x-ty)\,d\mu(y),
\]
and the corresponding maximal function
\[
\mathcal M_*^\mu f(x)
:=
\sup_{t>0}|\mathcal M_t^\mu f(x)|.
\]
We now formulate the second main result of the paper, which follows readily from Theorem \ref{thm: main conv bod}.
\begin{Thm}
\label{thm: main log conc}
For each $p\in (1,\infty)$ there exists a constant $C_p>0$ such that
\begin{align}
\label{eq:40}
\sup_{d\in\mathbb Z_+}\sup_{G\in \mathfrak U_{\rm LM}^d}\|\mathcal M_*^{\mu}\|_{L^p(\R^d)\to L^p(\R^d)}\le C_p.
\end{align}
\end{Thm}

One of the most important examples of an unconditional log-concave probability measure is $\mu_G$, defined by $d\mu_G(x):=\lambda_d(G)^{-1}\mathds{1}_G(x)\,dx$, where $G\in\mathfrak U_{\rm CB}^d$. The log-concavity of $\mu_G$ follows readily from the Brunn--Minkowski inequality \cite[Theorem 4.1]{Gardner}. This shows that Theorem \ref{thm: main log conc} trivially implies Theorem \ref{thm: main conv bod}. The reverse implication establishes the equivalence of the two theorems. Indeed, by Borell's theorem \cite[Theorem~1.1]{Borell}, every full-dimensional unconditional log-concave probability measure $\mu$ on $\mathbb R^d$ admits a log-concave density $p_\mu$. Choosing its upper-semicontinuous representative, the sets $G(s):=\{y\in\mathbb R^d:p_\mu(y)\ge s\}$ are unconditional convex bodies for $s\in(0,p_\mu(0))$. By the layer-cake representation and Tonelli's theorem, we obtain
\[
\mathcal M_t^\mu f(x)
=\int_0^{p_\mu(0)}\lambda_d(G(s))M_t^{G(s)}f(x)\,ds,
\]
since $p_\mu(y)=\int_0^{p_\mu(0)}\mathds{1}_{G(s)}(y)\,ds$. Taking the supremum over $t>0$, applying Minkowski's integral inequality, and using \eqref{eq:39}, we obtain \eqref{eq:40} with the same constant $C_p$. If $\mu$ is supported on a proper coordinate subspace, the conclusion follows from the lower-dimensional estimate and Fubini's theorem. Thus the two theorems are equivalent.

\subsection{Examples of unconditional convex bodies}
Here we list several examples of unconditional convex bodies that go well beyond those commonly encountered in harmonic analysis.

\begin{enumerate}[label*={\arabic*.}]

\item \emph{$1$-symmetric convex bodies.} 
Let $\|\cdot\|$ be a norm on $\mathbb R^d$ invariant under
coordinate permutations and coordinatewise sign changes.
Then its unit ball
\[
G=\{x\in\mathbb R^d:\|x\|\le1\}
\]
is an unconditional convex body. In particular, this class
contains the unit balls $B_p^d$ associated with the standard
$\ell^p$ norms on $\mathbb R^d$ for every $p\in[1,\infty]$,
including the cross-polytope $B_1^d$, the Euclidean ball
$B_2^d$, and the cube $B_\infty^d=[-1,1]^d$.

\item \emph{Orlicz balls.}
Let $\Phi_j:[0,\infty)\to[0,\infty)$,
$j\in[d]$, be continuous, convex, nondecreasing
functions satisfying $\Phi_j(0)=0$ and
$\lim_{t\to\infty}\Phi_j(t)=\infty$.
Then
\[
G=\Big\{x\in\mathbb R^d:
\sum_{j\in[d]}\Phi_j(|x_j|)\le1\Big\}
\]
is an unconditional convex body.
For arbitrary $p_1,\ldots,p_d\in[1,\infty)$,
this class includes bodies of the form
\[
G=\Big\{x\in\mathbb R^d:
\sum_{j\in[d]}|x_j|^{p_j}\le1\Big\}.
\]

\item \emph{Mixed-norm balls.}
Let $\mathbb I_1,\ldots,\mathbb I_m$ be a partition
of $[d]$, and let $p,q\in[1,\infty)$.
Then
\[
G=\Big\{x\in\mathbb R^d:
\sum_{k\in[m]}
\Big(\sum_{j\in\mathbb I_k}|x_j|^p\Big)^{q/p}
\le1\Big\}
\]
is an unconditional convex body.

\item \emph{Unconditional polytopes.}
Let $a_{kj}\ge0$ and $b_k>0$, where
$k\in[m]$ and $j\in[d]$. Then every bounded
set with nonempty interior of the form
\[
G=\bigcap_{k\in[m]}
\Big\{x\in\mathbb R^d:
\sum_{j\in[d]}a_{kj}|x_j|\le b_k\Big\}
\]
is an unconditional convex polytope.

\end{enumerate}

The class of unconditional convex bodies is also preserved
under invertible diagonal transformations, Cartesian products,
Minkowski sums, finite intersections, convex hulls of finite
unions, and polarity. In particular, rectangular boxes,
weighted $\ell^p$-balls, and coordinate-aligned ellipsoids
are obtained from classical $\ell^p$-balls by diagonal
transformations.

More generally, every unconditional convex body can be
characterized by its intersection with the positive orthant.
Indeed, let $K_+\subseteq \mathbb R_{\geq 0}^d$ be a compact
convex set containing $[0,\varepsilon]^d$ for some
$\varepsilon>0$ and satisfying $y\in K_+$ for every $x\in K_+$ such that $0\le y_j\le x_j$ for all $j\in [d]$.
Then
\[
G=\big\{x\in\mathbb R^d:
(|x_1|,\ldots,|x_d|)\in K_+\big\}
\]
is an unconditional convex body.
Conversely, every unconditional convex body
arises in this way by taking $K_+=G\cap \mathbb R_{\geq 0}^d$

\subsection{A brief history}
Dimension-free estimates in harmonic analysis have a long history,
dating back to the work of Stein \cite{Stein, SteinZygmund} and the
subsequent paper of Stein and Str\"omberg \cite{SteinStromberg}, which
initiated a systematic study of dimension-free estimates for
Hardy--Littlewood maximal operators associated with symmetric convex
bodies. In particular, Stein \cite{Stein, SteinZygmund} established that the Hardy--Littlewood
maximal operators associated with Euclidean balls are bounded on
$L^p(\mathbb R^d)$ for every $p\in(1,\infty]$, with bounds depending
only on $p$ and independent of the dimension $d$. A detailed proof of
this result was subsequently given by Stein and Str\"omberg
\cite{SteinStromberg}.

Shortly thereafter, Bourgain \cite{Bourgain convex bodies} proved dimension-free $L^2(\mathbb R^d)$ bounds for Hardy--Littlewood maximal operators associated with arbitrary symmetric convex bodies, uniformly in both the dimension and the underlying convex body.  This result was
extended to $L^p(\mathbb R^d)$ for $p\in(3/2,\infty]$ by Bourgain
\cite{BourgainLp} and independently by Carbery \cite{Carbery}. The
full range $p\in(1,\infty]$ was subsequently established for several
important classes of convex bodies. Müller \cite{Muller} proved
dimension-free estimates for the classical $\ell^q$-balls $B_q^d$ for
$p\in(1,\infty)$, with bounds depending only on $p$ and $q$.

The case of cubes, corresponding to $q=\infty$, remained open for
considerably longer and was ultimately settled by Bourgain in a
groundbreaking work \cite{BourgainCubes}. His result was further
extended by Sommer \cite{Sommer} to Cartesian products of Euclidean
balls of arbitrary dimensions, with bounds depending only on $p$,
uniformly in both the number of factors and their dimensions. For a
detailed account of the subject, we refer the interested reader to the
comprehensive survey by Deleaval, Gu{\'e}don, and Maurey \cite{DGM},
as well as the shorter survey \cite{BMSWsurvey}.

We remark that Theorem \ref{thm: main log conc} subsumes essentially
all previously known dimension-free estimates in the range
$p\in(1,3/2]$. In particular, it provides bounds uniform over all
classical $\ell^q$-balls $B_q^d$, for $q\in[1,\infty]$, thereby
unifying the results of Bourgain \cite{BourgainCubes} and M\"uller
\cite{Muller}. It also recovers the results of Sommer \cite{Sommer}
for Cartesian products of Euclidean balls of arbitrary
dimensions. However, the broader question of establishing
dimension-free estimates in the full range $p\in(1,\infty)$ for
arbitrary symmetric convex bodies remains open.

\subsection{Overview of the methods}
Broadly speaking, the architecture of our proof is based on Bourgain's
argument for cubes \cite{BourgainCubes}, with several significant
departures from the original approach. In what follows, we will focus
primarily on highlighting our contributions, referring to
\cite{BourgainCubes} for those parts of the argument that remain
applicable in our setting. In such cases, we will not elaborate
extensively on the methods, as detailed explanations are available in
\cite{DGM}.

It is rather surprising that Bourgain's general strategy
\cite{BourgainCubes} can be successfully adapted to such a broad class
of unconditional convex bodies, including many examples that are far
from exhibiting any obvious product structure. Even Bourgain himself
appeared to believe that his approach was essentially restricted to
the case of cubes, as he remarked:
\smallskip
\begin{center}
\begin{minipage}{0.75\textwidth}
\itshape
``While it is reasonable to believe that this statement holds
in general, our argument is based on a very explicit analysis
which does not immediately carry over to other convex
symmetric bodies.''; see \cite[p.~277]{BourgainCubes}. 
\end{minipage}
\end{center}
\smallskip

Our main contribution is to develop new tools and establish suitable variants of Bourgain's arguments that apply to general unconditional convex bodies.

The three most important and novel ingredients are:

\begin{enumerate}[label=(\roman*)]
\item The Fourier multiplier estimates established in Theorem \ref{Thm: multiplier exponential bound} in Section \ref{sec:fourier}, which reveal an intrinsic coordinate product structure of unconditional convex bodies at the level of the Fourier transforms of their characteristic functions.
\smallskip

\item The splitting \eqref{eq:43}, obtained from \eqref{eq:18} and \eqref{eq: splitting} using the heat operators, allows us to proceed even though the Fourier multiplier estimates in (i) (see Theorem \ref{Thm: multiplier exponential bound}) are weaker than those available for cubes in \cite{BourgainCubes}.

\item The boundary square-function estimate established in Theorem \ref{Thm: Smoothed Lq(ell2) boundary estimate} in Section \ref{sec: bound sq fun}, which exploits the behavior of the Fourier multipliers associated with unconditional convex bodies through estimates involving their boundaries. The symmetry of the underlying convex bodies plays a decisive role in obtaining the necessary cancellation.
\end{enumerate}

The underlying paradigm of our approach can be summarized by the following principle:
\smallskip

\begin{center}
\begin{minipage}{0.75\textwidth}
\centering
\itshape
``Unconditional convex bodies retain substantial coordinate product structure, even when such structure is not geometrically apparent.''
\end{minipage}
\end{center}
\smallskip

In the overview below, we focus on Theorem \ref{thm: main conv bod} for unconditional convex bodies, which, as explained above, is in fact equivalent to the more general Theorem \ref{thm: main log conc}. Without loss of generality, we may assume that $G\in\mathfrak U_{\rm CB}^d$ has volume one and is in isotropic position, that is, there exists a constant $I(G)>0$ such that
\[
\int_G(x\cdot\xi)^2\,dx=I(G)^2|\xi|^2,
\qquad \xi\in\mathbb R^d.
\]
Indeed, as explained in \cite{Bourgain convex bodies}, see also \cite{DGM},  every unconditional convex body can be placed in isotropic position by an invertible diagonal transformation, which preserves unconditionality, and the maximal inequality is invariant under invertible linear transformations.

The starting point is the same as in Bourgain's work \cite{BourgainCubes}. For $R>0$, let $K_R:=\mathds{1}_G\ast H_{1/R}$, where $H_t$ is the Gaussian kernel whose Fourier multiplier is $e^{-\pi t^2|\xi|^2}$ for $t>0$ and $\xi\in\mathbb R^d$. We consider the decomposition
\[
\mathds{1}_G
=
K_1+\sum_{s=1}^{\infty}
\big(K_{2^s}-K_{2^{s-1}}\big).
\]

By the $L^2(\mathbb R^d)$ almost-orthogonality argument used in \cite[inequality (1.16), p.~278]{BourgainCubes}, together with the standard Fourier multiplier estimates for symmetric convex bodies in isotropic position, we obtain
\[
\big\|
\sup_{t>0}
\big|f\ast(K_{2^s}-K_{2^{s-1}})_t\big|
\big\|_{L^2(\mathbb R^d)}
\lesssim
2^{-s/2}\|f\|_{L^2(\mathbb R^d)},
\]
where  $(F)_t(x):=t^{-d}F(x/t)$ denotes the $L^1$-dilation of $F\in L^1(\mathbb R^d)$ for $t>0$.
By interpolation,  it suffices to establish that, for every $\varepsilon>0$, $p\in(1,\infty)$, and $R\ge1$, we have
\begin{align}
\label{eq:41}
\big\|
\sup_{t>0}\big|f\ast(K_R)_t\big|
\big\|_{L^p(\mathbb R^d)}
\lesssim_{\varepsilon,p}
R^\varepsilon\|f\|_{L^p(\mathbb R^d)}.
\end{align}

The Fourier-analytic tools developed by Carbery \cite{Carbery} and M\"uller \cite{Muller} reduce inequality \eqref{eq:41} to establishing suitable bounds for the Fourier multiplier operator $T_R$ with the multiplier
\begin{align}
\label{eq:38}
|\xi|e^{-\pi |\xi|^2/R^2}m_G(\xi),
\end{align}
where
\begin{align}
\label{eq:42}
m_G(\xi):=\int_G e(-x\cdot\xi)\,dx
\end{align}
is the Fourier transform of $\mathds{1}_G$ and $e(\theta):=e^{2\pi{\bm i} \theta}$ for $\theta\in\mathbb R$. More precisely, it suffices to prove that for every $p\in(1,\infty)$, every $\varepsilon>0$, and every $R\ge1$, we have
\begin{equation}
\label{eq: TmR}
\|T_R\|_{L^p(\mathbb R^d)\to L^p(\mathbb R^d)}
\lesssim_{\varepsilon,p}R^\varepsilon,
\end{equation}
where the implicit constant is independent of the dimension $d\in\mathbb Z_+$ and the underlying convex body $G\subseteq\mathbb R^d$. This reduction relies on basic properties of log-concave densities and is explained in detail in \cite[Section 8.1]{DGM}, so we omit the details here. We also remark that \eqref{eq: TmR} holds trivially with $\varepsilon=1$ by Lemma \ref{lem: bd of xi exp(-xi^2)}, which immediately allows us to recover the dimension-free estimates of Bourgain \cite{BourgainLp}, Carbery \cite{Carbery}, and M\"uller \cite{Muller} in the range $p\in(3/2,\infty]$. Any improvement over the exponent $\varepsilon=1$ allows us to extend these estimates below the threshold $p=3/2$.

\subsubsection{\bf Splitting of $T_R$} 
Following Bourgain's approach \cite{BourgainCubes}, the main idea is to decompose $T_R$ into two Fourier multiplier operators
\begin{align}
\label{eq:44}
T_R:=T_R^1+T_R^2.
\end{align} 
It is important to emphasize that one of the main difficulties is to construct a decomposition that preserves not only the $L^2(\mathbb R^d)$ bounds but also dimension-free $L^p(\mathbb R^d)$ bounds. This requirement motivates an analytic approach to the splitting that avoids compactly supported bump multipliers while remaining compatible with the Fourier multiplier estimates in Theorem \ref{Thm: multiplier exponential bound}.

We shall now discuss the splitting. For every $i\in[d]$, let $H^{\{i\}}$ denote the heat operator with Fourier multiplier $e^{-\pi\xi_i^2}$ for $\xi\in\mathbb R^d$, and, for $v\in[0,1]$, we define
\begin{align}
\label{eq:18}
P_v:=\prod_{i\in[d]}\Big((1-v)\operatorname{Id}+vH^{\{i\}}\Big).
\end{align}
Observe that each $P_v$ is a contraction on $L^p(\mathbb R^d)$ for every $p\in[1,\infty]$, being a tensor product of convex combinations of contractions. For small $v$, the operator $P_v$ serves as an approximation to the identity, which will be essential to detect further cancellations.

Now, for $N\in\mathbb Z_+$ and $u\in[0,1/N]$, using operators \eqref{eq:18}, we consider
\[
S_{N,u}:=\sum_{n=0}^N(-1)^n\binom{N}{n}P_{nu}.
\]
Since $P_0=\operatorname{Id}$, using $S_{N,u}$, we may rewrite the identity operator as
\begin{equation}
\label{eq: splitting}
\operatorname{Id}
=S_{N,u}
+\sum_{n\in[N]}(-1)^{n+1}\binom{N}{n}P_{nu}.
\end{equation}
Identity \eqref{eq: splitting} immediately yields the desired decomposition $T_R=T_R^1+T_R^2$ in \eqref{eq:44}, where
\begin{align}
\label{eq:43}
T_R^1:=T_RS_{N,u},
\qquad\text{and}\qquad
T_R^2:=T_R-T_R^1.
\end{align}
Later in the paper, we will choose $u\in(0, 1]$ so that $-\log u\simeq\varepsilon\log R$. 

While the idea behind the decomposition \eqref{eq:44} originates in Bourgain's work \cite{BourgainCubes}, the operators defined in \eqref{eq:18}, which lead to the splitting \eqref{eq:43}, differ from those used by Bourgain. Following his approach, we would instead replace \eqref{eq:18} with
\begin{equation}
\label{eq: B dec}
P_v^{\mathrm B}:=\prod_{i\in[d]}T_{i,v},
\end{equation}
where $T_{i,v}$ denotes convolution in the $i$-th coordinate with the $L^1$-normalized dilation, at scale $v>0$, of a suitable bump function. Therefore, Bourgain's analogue of $S_{N,u}$ takes the form
\begin{equation}
\label{eq: B decS}
\operatorname{Id}
-
\sum_{k=0}^K
\sum_{\substack{S\subseteq[n]\\|S|=k}}
\prod_{i\in[n]\setminus S}T_{i,v}
\prod_{i\in S}(\operatorname{Id}-T_{i,v}),
\end{equation}
see \cite[equations (2.4)--(2.6)]{BourgainCubes}. Although $P_v^{\mathrm B}$ also approximates the identity as $v\to 0^+$, the way in which the dilation parameter $v$ enters the underlying bump function makes this construction unsuitable for our general $1$-unconditional setting. 
Consequently, our methods for estimating the two components in \eqref{eq:44}  differ substantially from those employed in \cite{BourgainCubes}.  
\begin{itemize}
\item[(i)] In the treatment of $T_R^1$, we will employ the
coordinatewise product estimates for the multiplier $m_G$
established in Theorem \ref{Thm: multiplier exponential bound}.
As we shall see shortly, this part is straightforward for
the cube $G=B_\infty^d$, whose Fourier multiplier has an explicit
product structure. However, the corresponding estimates are
far from obvious for general unconditional convex bodies
$G\in\mathfrak U_{\rm CB}^d$ in isotropic position.
The main difficulty is that there is no apparent reason
why the Fourier multiplier $m_G$ associated with an arbitrary
unconditional convex body should satisfy product-type
estimates analogous to those available for cubes.

\smallskip

\item[(ii)] In the treatment of $T_R^2$, we will exploit additional
decay of the corresponding  splitting multipliers, which translates into
smoothing properties at the level of their convolution kernels. We
will also use dimension-free bounds for the Riesz transforms
\cite{Stein}, as in the work of M\"uller \cite{Muller}. Crucially, the
treatment of $T_R^2$ will rely on the boundary square-function
estimate established in Theorem \ref{Thm: Smoothed Lq(ell2) boundary
estimate}, which exploits the geometry of unconditional convex bodies. While this step is relatively
straightforward for cubes in Bourgain's paper \cite{BourgainCubes}, it
requires a substantially more involved argument for general
unconditional convex bodies.
\end{itemize}

\subsubsection{\bf Bounding $T_R^1$}
For sufficiently large $N\in\mathbb Z_+$, depending only on $p$, and an appropriate choice of $u\in[0,1/N]$, it suffices to prove that
\begin{equation}
\label{eq: TR1}
\|T_R^1\|_{L^p(\mathbb R^d)\to L^p(\mathbb R^d)}
\lesssim_{p,N}1,
\end{equation}
where the implicit constant is independent of $R$, the dimension $d\in\mathbb Z_+$, and the underlying convex body $G\subseteq\mathbb R^d$. Thus, the contribution of $T_R^1$ to \eqref{eq: TmR} is, in fact, uniformly bounded in $R$.

The bound \eqref{eq: TR1} will be derived by interpolation between an easy $L^q(\mathbb R^d)\to L^q(\mathbb R^d)$ bound of order $R$ and a decaying $L^2(\mathbb R^d)\to L^2(\mathbb R^d)$ bound of order $R u^N.$ The crucial ingredient for the latter bound is the Fourier multiplier estimate from Theorem \ref{Thm: multiplier exponential bound}, which yields
\begin{equation}
\label{eq: mult prod bd}
|m_G(\xi)|\lesssim
\exp\Big(-c\sum_{j\in[d]}\min\{1,\xi_j^2\}\Big).
\end{equation}
However, estimate \eqref{eq: mult prod bd} would be of limited use without the splitting \eqref{eq: splitting}. To explain why, note that the operator $S_{N,u}$ is the $N$-th order finite difference of the operator-valued function $v\mapsto P_v$, that is,
\[
S_{N,u}
=\left.\operatorname{Dif}_u^N P_v\right|_{v=0},\qquad \text{ where } \qquad \operatorname{Dif}_u P_v:=P_v-P_{v+u}.
\]

In particular, $S_{N,u}$ is a polynomial in the variable $u$ whose terms of degree less than $N$ vanish.  Furthermore, Plancherel's theorem and repeated applications of the fundamental theorem of calculus reduce the problem of estimating the $L^2(\mathbb R^d)$ operator norm of $T_R^1$ to controlling $m_G(\xi)\,\partial_v^N p_v(\xi)$ uniformly for $\xi\in\mathbb R^d$ and $v\in[0,Nu]$, where $p_v$ denotes the Fourier multiplier of $P_v$. This is possible because $v$ enters the definition of $P_v$ as an averaging parameter.
Had we instead introduced $v$ by dilating the frequency variable, for instance through the multiplier $p_1(v\xi)$, differentiation with respect to $v$ would produce monomials in the coordinate frequencies. Controlling these factors by the same argument would require additional decay of $m_G$.
A related difficulty arises in Bourgain's splitting. To estimate the contribution to the remainder in \eqref{eq: B decS} from the region where many coordinate frequencies are large, Bourgain uses a product-type bound of the form \eqref{eq:45} for the Fourier multiplier of the cube, see \cite[inequality (2.10)]{BourgainCubes}. However, our estimate \eqref{eq: mult prod bd} for $m_G$ provides no additional decay in $|\xi_i|$ once $|\xi_i|>1$, and as we shall see shortly, such stronger multiplier estimates fail for general unconditional convex bodies.

\subsubsection{\bf A digression on Fourier multiplier estimates}
Before turning to the treatment of $T_R^2$, we briefly discuss what types of Fourier multiplier estimates can be expected for various convex bodies $G\subseteq\mathbb R^d$. Although this discussion is not needed for the proof, it sheds light on the considerations that led us to the particular form of Theorem \ref{Thm: multiplier exponential bound}.

Consider first the cube $B_{\infty}^d:=[-1/2,1/2]^d$ studied by Bourgain \cite{BourgainCubes}. Its Fourier multiplier has the explicit product representation
\begin{align}
\label{eq:47}
m_{B_{\infty}^d}(\xi)=\prod_{i\in[d]}\frac{\sin(\pi\xi_i)}{\pi\xi_i},
\end{align}
which immediately yields
\begin{align}
\label{eq:45}
|m_{B_{\infty}^d}(\xi)|
\le \prod_{i\in[d]}\min\left\{1,\big(\pi|\xi_i|\big)^{-1}\right\}.
\end{align}
This estimate is considerably stronger than \eqref{eq: mult prod bd} when some of the coordinates $\xi_i$ are large, as it provides additional polynomial decay in each such coordinate. It is worth emphasizing that this stronger estimate plays an essential role in both Bourgain's original argument \cite[proof of inequality (2.10)]{BourgainCubes} and its exposition in \cite[proof of Lemma 8.5]{DGM}.

Initially, we hoped that analogous coordinatewise polynomial decay estimates might hold for general unconditional convex bodies. This expectation was supported by our observation that such estimates remain valid for Euclidean balls, despite their lack of an explicit product structure. More precisely, for the Euclidean ball $B_2^d\subseteq\mathbb R^d$ normalized to have volume one, we can establish
\begin{equation}
\label{eq: mult ball}
|m_{B_2^d}(\xi)|
\le
\prod_{i=1}^d
\min\left\{1,(C|\xi_i|)^{-1/12}\right\},
\end{equation}
where $C>0$ is an absolute constant. This observation was rather surprising to us, since Euclidean balls do not exhibit any apparent coordinate product structure.

However, we soon realized that estimates of this type cannot hold for arbitrary unconditional convex bodies. Indeed, consider the $\ell^1$-ball $B_1^d$ normalized to have volume one, and take $\xi=(\eta,\ldots,\eta)\in\mathbb R^d$. The flat facets of the cross-polytope perpendicular to this direction imply that
\begin{equation}
\label{eq: mult cross-polytope}
\limsup_{\eta\to\infty}
|\xi|\,|m_{B_1^d}(\xi)|=c_d>0,
\end{equation}
where $c_d$ is a positive constant depending on the dimension.

This example demonstrates that coordinatewise polynomial
decay, which is essential in Bourgain's argument for cubes,
cannot be expected for general unconditional convex bodies.
Nevertheless, Theorem \ref{Thm: multiplier exponential bound}
reveals that a substantial amount of coordinate product
structure survives at the level of Fourier multipliers.
Although the resulting exponential estimate
\eqref{eq: mult prod bd} is weaker than \eqref{eq:45},
it becomes sufficient when combined with our
finite-difference splitting \eqref{eq: splitting}.
This is one of the key insights underlying our approach.

\subsubsection{\bf Bounding $T_R^2$}
Since $N\in\mathbb Z_+$ can be chosen depending only on $\varepsilon>0$ and $p\in(1,\infty)$, in view of the splitting \eqref{eq:43}, it suffices to establish
\begin{align}
\label{eq:46}
\|T_RP_v\|_{L^p(\mathbb R^d)\to L^p(\mathbb R^d)}
\lesssim_{\varepsilon,p}R^\varepsilon,
\end{align}
uniformly for $v\in\{u,2u,\ldots,Nu\}$. Indeed, combining \eqref{eq: TR1} and \eqref{eq:46} with \eqref{eq:44} and \eqref{eq:43}, we readily obtain the desired estimate \eqref{eq: TmR}, thereby completing the proof of Theorem \ref{thm: main conv bod}.

Following M\"uller \cite{Muller} and Bourgain \cite{BourgainCubes}, and using duality together with dimension-free estimates for the vector of Riesz transforms \cite{Stein}, it suffices to show, for every $q\in[2,\infty)$, that
\begin{equation}
\label{eq: main inequality}
\big\|(\mu_{i,R}\ast P_vf)_{i\in[d]}\big\|_{L^q(\mathbb R^d;\ell^2)}
\lesssim_{\varepsilon,q}R^\varepsilon\|f\|_{L^q(\mathbb R^d)},
\end{equation}
where $\mu_{i,R}:=\partial_iK_R=(\partial_i\mathds{1}_G)\ast H_{1/R}$ for every $i\in[d]$, and $\partial_i$ denotes the distributional $i$-th partial derivative. Inequality \eqref{eq: main inequality} is an analogue of Bourgain's \cite[inequality (1.29)]{BourgainCubes}, which played a crucial role in that paper. The explicit form of the multiplier $m_{B_{\infty}^d}$ in \eqref{eq:47} was essential to its proof. Here, we overcome the difficulties arising from the lack of such an explicit representation for general unconditional convex bodies.

For $G\in\mathfrak U_{\rm CB}^d$, the derivatives $\mu_{i,R}$ are regularizations of signed boundary measures   $\partial_i\mathds{1}_G$. We remark that for the cubes $B_\infty^d=[-1/2, 1/2]^d$, the measures $\partial_i\mathds{1}_{B_\infty^d}$ have a particularly simple structure. Namely, $\partial_i\mathds{1}_{B_\infty^d}$ is the tensor product of the difference of two Dirac measures at $-1/2$ and $1/2$ in the $i$-th coordinate and the characteristic function of the $(d-1)$-dimensional cube in the remaining coordinates. For general unconditional convex bodies, the structure of these boundary measures is considerably more complicated. Consequently, although we retain certain aspects of Bourgain's approach \cite{BourgainCubes}, our analysis will deviate significantly from his argument.

Now, expanding the product defining $P_v$ in \eqref{eq:18} appropriately, as in the proof of Corollary \ref{Cor: VR Pv Lq(ell2) bound}, we reduce \eqref{eq: main inequality} to proving the following two bounds
\begin{equation}
\label{eq: muiR TI}
\big\|(\mu_{i,R} \ast H^{\mathbb I} f)_{i \in \mathbb I} \big\|_{L^q(\mathbb R^d; \ell^2)}\lesssim_{\varepsilon,q} R^\varepsilon \|f \|_{L^q(\mathbb R^d)},
\end{equation}
and
\begin{equation}
\label{eq: muiR Gamma I}
\big\|(\mu_{i,R} \ast \Pi_i^{\mathbb I} f)_{i \in \mathbb I} \big\|_{L^q(\mathbb R^d; \ell^2)}\lesssim_{\varepsilon,q} R^\varepsilon \|f \|_{L^q(\mathbb R^d)},
\end{equation}
where 
\[
H^{\mathbb I}:= \prod_{j \in \mathbb I} H^{\{j\}}, \qquad\text{ and } \qquad \Pi_i^{\mathbb I}:=\big(\Id- H^{\{i\}}\big) \prod_{j \in \mathbb I \setminus \{i\}}H^{\{j\}}.
\]

Inequality \eqref{eq: muiR TI} has a fairly simple proof. Namely, we transfer the derivative $\partial_i$ from the definition of $\mu_{i,R}$ onto $H^{\mathbb I}$ and invoke once again the dimension-free boundedness of the vector of Riesz transforms \cite{Stein}, together with holomorphic functional calculus estimates for the heat semigroup \cite{Cowling}; see Lemma \ref{lem: bd of xi exp(-xi^2)}.

Before turning to inequality \eqref{eq: muiR Gamma I}, we remark that, apart from the case $q=2$, it is not immediately clear whether the estimate
\begin{equation}
\label{eq: GammiI bound}
\big\|(\Pi_i^{\mathbb I}f)_{i\in\mathbb I}\big\|_{L^q(\mathbb R^d;\ell^2)}
\lesssim_q \|f\|_{L^q(\mathbb R^d)}
\end{equation}
holds. Analogues of \eqref{eq: GammiI bound} were established in
\cite{BourgainCubes} using Pisier's theorem on holomorphic semigroups
\cite{Pisier} combined with Khintchine's inequality. Here, we avoid
the use of Pisier's theorem and instead establish \eqref{eq: GammiI
bound} by a direct martingale argument based on Rota's theorem
\cite{Rota}. This approach, together with the classical martingale
square-function inequality and Stein's vector-valued inequality for
conditional expectations \cite[Theorem 8, p.~103]{SteinTopics}, allows
us to obtain the desired $L^q(\mathbb R^d;\ell^2)$ estimate for
$(\Pi_i^{\mathbb I}f)_{i\in\mathbb I}$ defined in \eqref{eq:32}.

To establish \eqref{eq: muiR Gamma I}, we follow \cite[Section
3]{BourgainCubes} and introduce additional smoothing operators $L_i$,
for $i\in[d]$, acting by convolution in the $i$-th coordinate at a small
scale $t_0\in(0,1]$. The key property of these operators is their
approximate invariance under small translations, which allows us to
exploit cancellations arising from the boundary of $G$.

For every
$\mathbb I\subseteq[d]$ and $i\in\mathbb I$, we set
\[
L_{\mathbb I}^{(i)}
:=\prod_{j\in\mathbb I\setminus\{i\}}L_j,
\qquad
L_{\mathbb I}:=\prod_{j\in\mathbb I}L_j.
\]
The first step is to show that replacing the identity operator by $L_{\mathbb I}^{(i)}$ produces a small error. 
Combining a robust $L^2(\mathbb R^d)$ square-function estimate with interpolation, we obtain
\begin{align*}
\big\|
\big(\mu_{i,R}\ast(\Id-L_{\mathbb I}^{(i)})\Pi_i^{\mathbb I}f\big)_{i\in\mathbb I}
\big\|_{L^q(\mathbb R^d;\ell^2)}
\lesssim_q
t_0^{2/(q-1)}\|T_R\|_{L^q(\mathbb R^d)\to L^q(\mathbb R^d)}\|f\|_{L^q(\mathbb R^d)}.
\end{align*}

Since $t_0$ can be chosen sufficiently small, with $-\log t_0\simeq \varepsilon\log R$, the factor $t_0^{2/(q-1)}$ allows us to absorb this contribution through a bootstrap argument. Consequently, in view of \eqref{eq: GammiI bound}, the proof of \eqref{eq: muiR Gamma I} reduces to establishing the vector-valued estimate\begin{equation}
\label{eq: miR LI ine}
\big\|
\big(\mu_{i,R}\ast L_{\mathbb I}^{(i)}f_i\big)_{i\in\mathbb I}
\big\|_{L^q(\mathbb R^d;\ell^2)}
\lesssim_{\varepsilon,q}
R^\varepsilon
\big\|(f_i)_{i\in\mathbb I}\big\|_{L^q(\mathbb R^d;\ell^2)}.
\end{equation}

Inequality \eqref{eq: miR LI ine} will follow from Theorem \ref{Thm:
Smoothed Lq(ell2) boundary estimate} with $t_0$ choosen as above. This
is another point where our argument departs significantly from
Bourgain's approach for cubes. The corresponding result in \cite[Lemma
9]{BourgainCubes} relies heavily on the particularly simple structure
of the distributional derivatives $\partial_i\mathds{1}_{B_\infty^d}$. For
general unconditional convex bodies, these derivatives have a
considerably more complicated geometric structure, requiring a more
delicate analysis.

Here, instead, our approach relies on a suitable decomposition of the signed boundary measures $\nu_i:=\partial_i\mathds{1}_G$. To describe it, let $G_i:=G\cap e_i^\perp$ and define the function $g_i:G_i\to\mathbb R_{\ge0}$ by
\[
g_i(z):=\sup\{s\ge0:z+se_i\in G\}.
\]
For example, when $G=B_\infty^d=[-1/2,1/2]^d$, we have $g_i(z)=1/2$ for every $z\in G_i$. More generally, by the convexity and unconditionality of $G$, the section of $G$ along the line $z+\mathbb Re_i$ is a symmetric interval with endpoints $z\pm g_i(z)e_i$. Consequently, the distribution $\nu_i$ admits the representation

\[
\int_{\mathbb R^d}\psi(x)\,d\nu_i(x)
=
\int_{G_i}
\big[\psi(z-g_i(z)e_i)-\psi(z+g_i(z)e_i)\big]\,dz,
\]
for every $\psi\in C_c^\infty(\mathbb R^d)$, where $dz$ denotes the $(d-1)$-dimensional Lebesgue measure on $e_i^\perp$.

Taking $h=R^{-1}$, we further  decompose $\nu_i:=\nu_i^{<h}+\nu_i^{\ge h}$,
where the two measures correspond respectively to the regions
\[
G_i^{<h}:=\{z\in G_i:g_i(z)<h\},
\qquad\text{ and } \qquad 
G_i^{\ge h}:=\{z\in G_i:g_i(z)\ge h\}.
\]

This decomposition separates the boundary contributions according to the lengths of the corresponding coordinate sections of $G$. Such a decomposition is unnecessary for cubes, since $g_i(z)=1/2$ for every $z\in G_i$. For general unconditional convex bodies, however, the section lengths $g_i(z)$ vary with $z\in G_i$ and may become arbitrarily small near the boundary of $G_i$. This presents one of the main geometric difficulties in our argument.

More precisely, in the region $G_i^{<h}$, the two boundary points $z\pm g_i(z)e_i$ are separated by less than $2h$, allowing us to exploit cancellation between their contributions at the smoothing scale $h$; see Lemma \ref{Lem: Gaussian derivative convolution Lq(ell2) estimate}. In the complementary region $G_i^{\ge h}$, the coordinate sections have lengths at least $2h$, so that the corresponding boundary points $z\pm g_i(z)e_i$ are separated by at least twice the Gaussian smoothing scale $h$. In this regime, the cancellation between these two boundary contributions is ineffective, and we instead exploit the geometry of the section functions $g_i$. By the convexity and unconditionality of $G$, these functions are concave and invariant under coordinatewise sign changes. In particular, their superlevel sets $G_i^{\ge h}$ are themselves unconditional convex bodies in the hyperplane $e_i^\perp$. This structure allows us to control the geometry of the boundary through the coordinate sections of $G$, rather than through estimates involving its curvature or surface measure. Indeed, the distributional derivatives $\partial_i\mathds{1}_G$ admit representations in terms of Lebesgue measure on $G_i$, with no additional factors involving the gradients of $g_i$. The smoothing operators $L_{\mathbb I}^{(i)}$, acting in the transverse coordinate directions, can then be combined with geometric and distributional estimates for unconditional convex bodies to control the contributions from these sections. This is the main mechanism behind our treatment of the long-section regime and is substantially different from the argument for cubes in \cite{BourgainCubes}.

\subsection*{Our work on this problem} 
The idea of investigating Stein's question \cite[Problem (c), p.~203]{Stein87} for unconditional convex bodies dates back to 2017. For several years, however, we made no progress and even considered seeking a negative answer by showing that the bounds in Müller's result \cite{Muller} for $B^q$-balls could not be made uniform in $q\in[1,\infty)$.
 In April 2022, we realized that some aspects of Bourgain's argument \cite{BourgainCubes} could be adapted beyond cubes. This led us to focus on $1$-symmetric convex bodies, that is, bodies that are both invariant under coordinate permutations and unconditional. At that stage, we had no firm expectation as to whether Stein's question would have a positive or negative answer, and both possibilities seemed equally plausible to us.

By August 2025, we had developed the structure of the proof in the permutation-invariant setting. This included the Fourier transform estimates in Proposition \ref{Prop: Exp bound for mult over subset of
frequencies}, the boundary square function estimates in Theorem~\ref{Thm: Smoothed Lq(ell2) boundary estimate}, and the idea of using heat operators in contractions~\eqref{eq:18}. We also proved that the Fourier multipliers of Euclidean balls satisfy the product-type decay estimate \eqref{eq: mult ball}, whereas the corresponding estimate fails for cross-polytopes, as shown by \eqref{eq: mult cross-polytope}. The estimates for Euclidean balls led us to believe that the bounds in Müller's result \cite{Muller} for $B^q$-balls might hold uniformly in $q\in[1,\infty)$. At that stage, we were seeking product-type Fourier decay estimates for $B^q$-balls that were uniform in $q\in(2,\infty)$.
At the same time, we believed that most of the ingredients of our proof could be adapted to general unconditional convex bodies, although we had not explored this possibility systematically. We also suspected that the estimates in Theorem~\ref{Thm: multiplier exponential bound} might suffice in place of full product-type decay of the multiplier.

\subsection*{AI statement} 

We began experimenting with AI on this project around January 2026, but for several months these efforts led to no progress. To our surprise, in early September 2026 AI produced a proof of Proposition~\ref{Prop: Bound on mult in terms of inverses of frequencies} in the permutation-invariant case, using results of Nayar and Tkocz \cite{NT}. We quickly realized that the assumption of permutation invariance was unnecessary and extended the argument to general unconditional convex bodies. This development gave us motivation to return to our original goal of answering Stein's question for all unconditional convex bodies.

In the process, we introduced the new splitting~\eqref{eq: splitting} and removed the assumption of permutation invariance from both the multiplier estimates in Theorem~\ref{Thm: multiplier exponential bound} (by combining Proposition~\ref{Prop: Bound on mult in terms of inverses of frequencies} with our Proposition~\ref{Prop: Exp bound for mult over subset of frequencies}) and the boundary square function estimates in Theorem~\ref{Thm: Smoothed Lq(ell2) boundary estimate}. 
To derive the latter result, we also used AI to extend our argument from the permutation-invariant case to general unconditional convex bodies. 
In particular, following our suggestion, AI formalized our arguments leading to Theorem~\ref{Thm: Smoothed Lq(ell2) boundary estimate}, allowing the level $h$, previously fixed at $1$, to vary. This amounted only to a technical elaboration of our existing proof in the permutation-invariant setting. However, we must admit that the proof of Proposition~\ref{Prop: Bound on mult in terms of inverses of frequencies}, despite its surprising simplicity, would probably have taken us a long time to find on our own. We would not have thought to take the absolute value of the product of cosine functions before integrating by parts; our instinct would have been to integrate by parts first and take absolute values afterward.

AI was also used to prepare an initial draft of this paper from the authors' notes. Apart from the specific contributions described above, all mathematical ideas, the overall proof strategy, and the underlying intuitions were developed by the authors.

\subsection*{Concluding remarks}

Finally, we emphasize that there are symmetric convex bodies whose Fourier multipliers do not satisfy the conclusion of Theorem~\ref{Thm: multiplier exponential bound}. Answering Stein's question for general symmetric convex bodies would therefore require substantially new ideas, which are not yet apparent to us.

\section{Notation and basic tools}
\label{sec:not}
We now set up the notation that will be used throughout the article. 
\subsection{Basic notation}
The sets $\mathbb Z$, $\mathbb Q$, $\mathbb R$, and $\mathbb C$ have their standard meanings. The set of nonnegative integers is denoted by $\mathbb N:=\{0,1,2,\dots\}$, while $\mathbb Z_+:=\{1,2,\dots\}$ denotes the set of  positive integers. Similarly, $\mathbb R_+:=(0,\infty)$ denotes the positive real numbers, and $\mathbb R_{\geq 0}:=[0,\infty)$ denotes the nonnegative real numbers. 
 For any $x\in\mathbb R$, we define the floor and ceiling functions, respectively, by
\[
\lfloor x\rfloor:=\max\{n\in\mathbb Z:n\leq x\},
\qquad\text{and}\qquad
\lceil x\rceil:=\min\{n\in\mathbb Z:n\geq x\}.
\]

For
any $N\in\mathbb R_+$, we define $[N]:=\Z_+\cap(0, N]=\{1,2,\ldots, \lfloor N\rfloor\}$. Finally, if $A$ is a set, then its indicator function is denoted by $\mathds{1}_{A}$. When $A$ is finite, its number of elements is denoted by $|A|\in \mathbb N$. If $S$ is a statement, then $\mathds{1}_{S}$ denotes its indicator, equal to $1$ if $S$ is true and $0$ if $S$ is false. In particular, we have $\mathds{1}_{x\in A} \equiv \mathds{1}_{A}(x)$.

\subsection{Asymptotic notation}
Throughout this paper, the letter $d\in\mathbb{Z}_{+}$ is reserved for the dimension, and all implied constants, unless otherwise specified, are independent of $d$. For two nonnegative quantities $A, B\ge 0$, we write $A\lesssim_{\delta} B$ if there exists an absolute constant $C_{\delta}>0$, depending only on $\delta>0$, such that $A\leq C_{\delta}B$. We write $A\simeq_{\delta} B$ when $A\lesssim_{\delta} B$ and $B\lesssim_{\delta} A$ hold simultaneously. We omit the subscript $\delta$ when its dependence is irrelevant.

\subsection{Euclidean spaces}
The $d$-dimensional Euclidean space $\mathbb R^d$ will be equipped with the standard basis $\{e_j:j\in[d]\}\subseteq \mathbb R^d$ and the standard inner product
\[
x\cdot\xi:=\sum_{k\in[d]}x_k\xi_k\quad \text{ for } \quad x=(x_1,\ldots,x_d), \ \xi=(\xi_1,\ldots,\xi_d)\in\mathbb R^d.
\]
This inner product induces the Euclidean norm $|x|_2:=\sqrt{x\cdot x}$, which we abbreviate to $|x|$. The Hadamard product of two vectors $x=(x_1,\ldots,x_d), \ y=(y_1,\ldots,y_d)\in\mathbb R^d$ is denoted by
\[
x\odot y:=(x_1y_1,\ldots,x_dy_d)\in\mathbb R^d.
\]

For every $i\in[d]$ and every vector $x\in\mathbb R^d$, we will also use the convenient notation
\[
x_{\{i\}^c}:=(x_1,\ldots,x_{i-1},0,x_{i+1},\ldots,x_d)\in\mathbb R^d.
\]
For every set $A\subseteq\mathbb R^d$, its orthogonal complement is denoted by
\[
A^\perp:=\{x\in\mathbb R^d:x\cdot\xi=0\text{ for every }\xi\in A\}.
\]
If $A=\{x\}$ for some $x\in\mathbb R^d$, we abbreviate $\{x\}^\perp$
to $x^\perp$. 

\subsection{Function spaces}
All vector spaces in this paper will be defined over $\mathbb C$. The triple $(X, \mathcal B(X), \mu)$ is a measure space $X$ with $\sigma$-algebra $\mathcal B(X)$ and $\sigma$-finite measure $\mu$. 
The space of all measurable functions  whose modulus is integrable with $p$-th power is denoted by $L^p(X)$ for $p\in(0, \infty)$, whereas $L^{\infty}(X)$ denotes the space of all essentially bounded measurable functions. More generally, if $(B, \| \cdot  \|_B)$ is a  separable normed vector space, then  $L^{p}(X;B)$ denotes the space of all measurable functions $F \colon X\to B$ (up to $\mu$-almost everywhere equivalence) such that
\begin{align*}
\|F\|_{L^{p}(X;B)} := \left\|\|F\|_B\right\|_{L^{p}(X)}<\infty.
\end{align*}
Throughout the paper, $X$ will denote either the $d$-dimensional
Euclidean space $\mathbb R^d$ or a Lebesgue measurable subset thereof,
equipped with the Lebesgue $\sigma$-algebra $\mathcal L(\mathbb R^d)$
and the Lebesgue measure $d\lambda_{d}(x):=dx$, where
$\lambda_{d}(E):=\int_{\mathbb R^d}\mathds{1}_E(x)\,dx$ denotes the
Lebesgue measure of  $E\in\mathcal L(\mathbb R^d)$. 

If \(X\) is equipped with the counting measure $|E|:=\sum_{x\in X}\delta_x(E)$ for $E\subseteq X$,
where \(\delta_x\) denotes the Dirac measure at \(x\in X\), we shall further abbreviate \(L^p(X)\) and \(L^p(X;B)\) as \(\ell^p(X)\) and \(\ell^p(X;B)\), respectively. The spaces $\ell^p(X)$ will usually be considered when $X=\mathbb I$ is finite; in particular, $B=\ell^q(\mathbb I)$ is then finite-dimensional and hence separable. For  $F=(F_i)_{i\in\mathbb I}\in L^p(X;\ell^q(\mathbb I))$, we will further write
\[
\|F\|_{L^p(X;\ell^q(\mathbb I))}
=
\|(F_i)_{i\in\mathbb I}\|_{L^p(X;\ell^q)}
=
\left\|\|F\|_{\ell^q(\mathbb I)}\right\|_{L^p(X)}.
\]

For a continuous linear map $T\colon B_1\to B_2$ between normed vector spaces $B_1=(B_1,\|\cdot\|_{B_1})$ and $B_2=(B_2,\|\cdot\|_{B_2})$, its operator norm will be denoted by $\|T\|_{B_1\to B_2}:=\sup_{\|f\|_{B_1}\leq1}\|Tf\|_{B_2}$. We will usually have either $B_1=B_2=L^p(X)$ or $B_1=L^p(X)$ and $B_2=L^p(X;\ell^q(\mathbb I))$.

We conclude with a consequence of Khintchine's inequality, which allows us to upgrade the $L^q(X)\to L^q(X;\ell^2)$ boundedness of an operator to its $L^q(X;\ell^2)\to L^q(X;\ell^2)$ boundedness.
\begin{Lem}[Vector-valued estimates] \label{Lem: Lq to Lq(ell2) bound boosted to Lq(ell2) to Lq(ell2)}
Let $(X,\mathcal B(X),\mu)$ be a $\sigma$-finite measure space, let $q\in(1,\infty)$, and let $\mathbb I\subseteq\mathbb Z_+$ be an index set. For every $i\in\mathbb I$, let $B_i:L^q(X)\to L^q(X)$ be a bounded linear operator. If $\|(B_i)_{i \in \mathbb I}\|_{L^q(X) \to L^q(X; \ell^2)} \le A$,
then for any $(f_i)_{i \in \mathbb I} \in L^q(X; \ell^2)$ we have
\begin{equation*}
\left\|(B_if_i)_{i \in \mathbb I} \right\|_{L^q(X; \ell^2)}
\lesssim_q A \left\| (f_i)_{i \in \mathbb I} \right\|_{L^q(X; \ell^2)}.
\end{equation*}
Here the implicit constant depends only on $q$ and is independent of the underlying space.
\end{Lem}
\begin{proof}
It is a simple consequence of Khintchine's inequality, we omit the details.
\end{proof}

\subsection{Log-concave functions and measures}
We now gather simple facts about log-concave functions. A function $f:\mathbb R^d\to \mathbb R_{\ge0}$ is called
\emph{log-concave} if
\begin{align}
\label{eq:6}
f((1-\theta)x+\theta y)
\ge f(x)^{1-\theta}f(y)^\theta
\end{align}
for all $x,y\in\mathbb R^d$ and $\theta\in(0,1)$.
Equivalently, $\log f$ is concave 
with the convention $\log 0=-\infty$. If $f$ is additionally symmetric, i.e. $f(x)=f(-x)$ for every $x\in\mathbb R^d$, then by \eqref{eq:6} with $\theta=1/2$ we have $f(0)
\ge \big(f(x)f(-x)\big)^{1/2}
=f(x)$.
Thus, $f$ attains its maximum at $x=0$.

Finally, we introduce the corresponding notion of log-concavity for measures. A locally finite Borel measure $\mu$ on $\mathbb R^d$ is called \emph{log-concave} if, for every pair of nonempty compact sets $A,B\subseteq\mathbb R^d$ and every $\theta\in(0,1)$, we have
\[
\mu((1-\theta)A+\theta B)
\ge
\mu(A)^{1-\theta}\mu(B)^\theta.
\]
The $d$-dimensional Lebesgue measure $\lambda_d$ is log-concave by the Brunn--Minkowski inequality {\cite[Theorem
4.1]{Gardner}}. 
\subsection{Convex bodies in $\mathbb R^d$} Let \(G\subseteq\mathbb R^d\) be a \emph{convex body}, that is, compact, convex set with nonempty interior. By convexity of \(G\), the function $\mathds 1_G$ satisfies \eqref{eq:6} and is therefore log-concave, and consequently  the probability measure $\mu_G$ given by
\begin{align}
\label{eq:3}
d\mu_G(x):=\lambda_d(G)^{-1}\mathds{1}_G(x)\,dx
\end{align}
is log-concave by the Brunn--Minkowski inequality. For \(t\in\mathbb R_+\), let \(tG:=\{tx:x\in G\}\) denote the dilation of \(G\). Then, see \eqref{eq:36},
\[
M_t^Gf(x)=\mu_{tG}*f(x)
\]
for every $x\in\mathbb R^d$ and every function \(f\) for which both sides are well-defined.

\subsection{Unconditional measures and  convex  bodies}
Throughout the paper, we will work with unconditional measures and convex bodies.
A Borel measure $\mu$ on $\mathbb R^d$ is called
\emph{unconditional} if
\[
\mu(\varepsilon \odot A)=\mu(A)
\]
for every Borel set $A\subseteq\mathbb R^d$ and every
$\varepsilon=(\varepsilon_1,\ldots,\varepsilon_d) \in\{-1,1\}^d$,
where $\varepsilon \odot A :=\{\varepsilon \odot x:x\in A\}$.
Equivalently, if $d\mu(x)=p_{\mu}(x)\,dx$, then $\mu$ is unconditional
if and only if $p_{\mu}(\varepsilon \odot x) =p_{\mu}(x) $ for almost
every $x\in\mathbb R^d$ and every choice $\varepsilon \in\{-1,1\}^d$.
Similarly, a convex body $G\subseteq\mathbb R^d$ is called
\emph{unconditional} if $\varepsilon\odot x\in G$ for every $x\in G$
and every $\varepsilon\in\{-1,1\}^d$. Clearly, every dilation \(tG\), with \(t\in\mathbb R_+\), of an unconditional convex body \(G\) is also unconditional.  The collection of all
unconditional convex bodies in $\mathbb R^d$ will be denoted by
$\mathfrak U_{\rm CB}^d$. In particular, unconditionality implies symmetry for
measures, that is, $\mu(A)=\mu(-A)$ for every Borel set
$A\subseteq\mathbb R^d$, and central symmetry for convex bodies, that
is, $G=-G$.

\subsection{Isotropic position}
Let $\mu$ be a full-dimensional symmetric log-concave probability
measure on $\mathbb R^d$, that is, a log-concave probability measure
whose support is not contained in any proper affine subspace of
$\mathbb R^d$ and such that $\mu(A)=\mu(-A)$ for every Borel set
$A\subseteq\mathbb R^d$.  By a result of Borell \cite{Borell}, such a
measure is absolutely continuous with respect to Lebesgue measure and
admits a log-concave density $p_\mu$. We say that $\mu$ is in
\emph{isotropic position} if $p_\mu(0)=1$ and there exists a constant
$I_\mu>0$, called the \emph{isotropic constant} of $\mu$, such that
\begin{align}
\label{eq:9}
\int_{\mathbb R^d}
(x\cdot\xi)^2\,d\mu(x)
=
I_\mu^2|\xi|^2
\end{align}
for every $\xi\in\mathbb R^d$. It is well known that every full-dimensional symmetric log-concave probability
measure $\mu$ on $\mathbb R^d$ can be transformed into
isotropic position by an invertible linear transformation.
The resulting measure remains symmetric and log-concave.

The preceding definition agrees with the usual notion
of isotropic position for symmetric convex bodies, see for instance \cite{Bourgain convex bodies}.
Indeed, let $G\subseteq\mathbb R^d$ be a symmetric
convex body, and let $\mu_G$ be the uniform probability
measure on $G$ defined in \eqref{eq:3}.
We say that $G$ is in \emph{isotropic position} if
$\mu_G$ is in isotropic position, that is, if $p_{\mu_G}(0)=\lambda_d(G)^{-1}=1$
and \eqref{eq:9} holds with $\mu_G$ in place of $\mu$.
In this case, the corresponding isotropic constant
will be denoted by $I(G):=I_{\mu_G}>0$.

We will also need distributional estimates for unconditional convex bodies due to Bobkov and Nazarov \cite[Proposition 2.3, p.~57]{BobkovNazarov}, which take the following form.
\begin{Prop}[Distributional estimates]
\label{BN}
There exists a constant $C_{\rm DE}>0$ independent of dimension such that for every  unconditional convex body $G\subseteq\mathbb R^d$ in isotropic position and  for every $u_1,\ldots, u_d\ge 0$ and any set $\mathbb J\subseteq[d]$, we have
\begin{align}
\label{eq:4}
\lambda_d\Big(\bigcap_{j\in\mathbb J}\{x\in G: |x_j|\le u_j\}\Big)\le \prod_{j\in\mathbb J}(2C_{\rm DE}\, u_j),
\end{align}
and
\begin{align}
\label{eq:5}
\lambda_d\Big(\bigcap_{j\in\mathbb J}\{x\in G: |x_j|\ge u_j\}\Big)\le \exp\Big(-\frac{2}{\sqrt{6}}\sum_{j\in\mathbb J}u_j\Big).
\end{align}
\end{Prop}
\begin{proof}
To prove inequality \eqref{eq:4} we will identify $\mathbb R^d$ with $\mathbb R^{\mathbb J}\times\mathbb R^{\mathbb J^c}$, where ${\mathbb J^c}:=[d]\setminus \mathbb J$, and assume that $m=|\mathbb J|\ge1$. Let $\mu_{\mathbb J}$ be the measure corresponding to the  
 marginal density
\[
p_{\mathbb J}(y):=
\int_{\mathbb R^{\mathbb J^c}}
\mathds{1}_G(y,z)\,dz,
\qquad y\in\mathbb R^{\mathbb J}.
\]
Since, $p_{\mathbb J}$ is
log-concave, we deduce that $p_{\mathbb J}$
is centered and attains its maximum at the origin.
By \cite[Proposition 3.1]{BobkovNazarov} there exists 
a constant $C_0>0$ independent of the dimension such that
\begin{align}
\label{eq:10}
p_{\mathbb J}(0)\le \bigg(\frac{C_0}{I(G)}\bigg)^{m}\le \big(2\pi e C_0^2\big)^{m/2},
\end{align}
since $I(G)\ge (2\pi e)^{-1/2}$ by using \cite[inequality (2.2)]{BobkovNazarov}. 
Taking $C_{\rm DE}:=\big(2\pi e C_0^2\big)^{1/2}$ and using \eqref{eq:10}, inequality \eqref{eq:4} follows by observing that
\begin{align*}
&\lambda_d\Big(
\bigcap_{j\in\mathbb J}
\{x\in G:|x_j|\le u_j\}
\Big)
=
\int_{\prod_{j\in\mathbb J}[-u_j,u_j]}
p_{\mathbb J}(y)\,dy\le 
p_{\mathbb J}(0)\prod_{j\in\mathbb J}(2u_j).
\end{align*}
This completes the proof of inequality \eqref{eq:4}. Inequality \eqref{eq:5} follows from
\cite[Proposition 2.3]{BobkovNazarov}.
\end{proof}

\subsection{Fourier transform and multipliers}  
Throughout the paper, we write $e(\theta):=e^{2\pi {\bm i}\theta}$ for every $\theta\in\mathbb R$, where ${\bm i}:=\sqrt{-1}$ denotes the imaginary unit. The Fourier transform and inverse Fourier transform of $f\in L^1(\mathbb R^d)$ will be denoted, respectively, by
\begin{align*}
\mathcal F_{\R^d} f(\xi) &:= \int_{\R^d} f(x) e(-x\cdot \xi)\ dx,\qquad \xi\in\R^d,\\
 \mathcal F_{\R^d}^{-1} f(x) &:= \int_{\R^d} f(\xi) e(x\cdot \xi)\ d\xi,\qquad x\in\R^d.
 \end{align*}
 We will further abbreviate $\mathcal F_{\R^d} f$ to $\widehat{f}$. 
For $\mathfrak m \in L^\infty(\mathbb R^d)$, we define the multiplier operator by  
\begin{align}
\label{eq:11}
T_{\mathbb R^d}[\mathfrak m]f(x) := \int_{\mathbb R^d} \mathfrak m(\xi) \, \mathcal F_{\mathbb R^d}f(\xi) \, e(x \cdot \xi) \, d\xi, \qquad x\in \mathbb R^d,
\end{align}
where \(f:\mathbb R^d\to\mathbb C\) is any function (for instance, a
Schwartz function) for which the formula is well-defined.  When
greater precision is needed, we will write
$T_{\mathbb R^d}[\mathfrak m(\xi)]f(x)$ to emphasize that the
multiplier $\mathfrak m$ is a function of the frequency variable
$\xi\in\mathbb R^d$.
Using \eqref{eq:11} and the measure \(\mu_G\) defined in \eqref{eq:3}, we see that for every Schwartz function \(f:\mathbb R^d\to\mathbb C\), we can write
\[
M_t^Gf(x)=\mu_{tG}*f(x)=T_{\mathbb R^d}[m_{tG}]f(x)
\]
for all \(x\in\mathbb R^d\) and \(t\in\mathbb R_+\), where
\begin{align}
\label{eq:2}
m_G(\xi):=\int_{\mathbb  R^d} e(-x\cdot\xi)\,d\mu_G(x),
\end{align}
for every \(\xi\in\mathbb R^d\). A simple change of variables yields \(m_{tG}(\xi)=m_G(t\xi)\). Since \(G\subseteq \mathbb R^d\) is assumed to be an unconditional convex body in isotropic position  throughout the paper, we may  write
\begin{align}
\label{eq:12}
m_G(\xi)=\int_G \prod_{j\in[d]} \cos(2\pi \xi_j x_j)\,dx.
\end{align}
Identity \eqref{eq:12} will be critical in our further analysis of the multiplier $m_G$.

\subsection{Heat operators} \label{ssec:heat}
The heat operators $H^{\{j\}}$ acting on the $j$-th coordinate of $\mathbb R^d$ are defined as Fourier multiplier operators $H^{\{j\}}:=T_{\mathbb R^d}[h_j]$, where the multiplier is given by $h_j(\xi):=e^{-\pi \xi_j^2}$ for $\xi\in\mathbb R^d$. For every $\mathbb I\subseteq[d]$, we also consider the heat operator acting on the coordinates indexed by $\mathbb I$, defined by
\begin{align}
\label{eq:30}
H^{\mathbb I}:=\prod_{j\in\mathbb I}H^{\{j\}}.
\end{align}
We also define the function $H(x)=e^{-\pi|x|^2}$ for $x\in\mathbb R^d$. For every $t\in\mathbb R_+$, we denote by $H_t$ the $L^1$-dilation of the convolution kernel of $H$, defined by $H_t(x):=t^{-d}H(x/t)$ for $x\in\mathbb R^d$, 
so that $\widehat{H_t}(\xi)=\widehat{H}(t\xi)=e^{-\pi t^2|\xi|^2}$ for every $\xi\in\mathbb R^d$.

\medskip

We can now introduce the following kernels and operators, which will
play essential roles in our subsequent analysis. Namely, using the
heat operators, for every $v\in[0,1]$, we define
\begin{equation}
\label{eq:31}
P_v:=\prod_{j\in[d]}\big((1-v)\Id+vH^{\{j\}}\big).
\end{equation}
Note that $P_v$ is a positive contraction on $L^p(\R^d)$ for every $p\in[1,\infty]$.

Further, for every $R\in\mathbb R_+$, we define
\begin{equation}
\label{eq:28}
K_{G, R}:=\mathds{1}_G\ast H_{1/R},
\qquad\text{ and } \qquad 
{\bm\mu}_{G, R} f:=(\mu_{G; i,R}\ast f)_{i\in[d]},
\end{equation}
where $\mu_{G; i,R}:=\partial_i K_{G, R}$ for every $i\in[d]$, and
$\partial_i$ denotes the distributional partial derivative with
respect to the $i$-th coordinate. We will further abbreviate $K_{G,R}$, ${\bm\mu}_{G,R}$, and $\mu_{G;i,R}$ by $K_R$, ${\bm\mu}_R$, and $\mu_{i,R}$, respectively, since the underlying unconditional convex body $G\subseteq\mathbb R^d$ will always be clear from the context.
In particular,
$\mu_{i,R}=\partial_i(\mathds{1}_G*H_{1/R})=\mathds{1}_G*(\partial_iH_{1/R})$.
We
also see that
$\widehat{\mu_{i,R}}(\xi)=2\pi {\bm i}\xi_i\widehat{K_R}(\xi)$ for
every $\xi\in\mathbb R^d$, revealing a connection with the Riesz
transforms.

\subsection{Riesz operators}

 Recall that the $j$-th Riesz transform $R^{\{j\}}$ is
the Fourier multiplier operator defined by
$R^{\{j\}}:=T_{\mathbb R^d}[r_j]$, where
$r_j(\xi):={\bm i}\xi_j|\xi|^{-1}$ for
$\xi\in\mathbb R^d\setminus\{0\}$. We denote the corresponding vector
of Riesz transforms by
$R_{\mathbb R^d}:=(R^{\{j\}})_{j\in[d]}$. Then we
immediately see that
\begin{align}
\label{eq:29}
\bm\mu_R f
=(\mu_{i,R}*f)_{i\in[d]}
=R_{\mathbb R^d}(-\Delta_{\mathbb R^d})^{1/2}(K_R*f),
\end{align}
where $\Delta_{\mathbb R^d}:=\sum_{j\in[d]}\partial_j^2$ denotes the
Laplace operator on $\mathbb R^d$, and its fractional power $(-\Delta_{\mathbb R^d})^{1/2}$ is the Fourier multiplier operator with multiplier $\mathbb R^d\ni\xi\mapsto 2\pi|\xi|$.

\subsection{Splitting operators}
 For $\emptyset \ne \mathbb I \subseteq [d]$ and $i \in \mathbb I$, using \eqref{eq:30}, we further define 
 \begin{equation}
 \label{eq:32}
\Pi_i^{\mathbb I}:=\big(\Id- H^{\{i\}}\big)H^{\mathbb I \setminus \{i\}}= \big(\Id- H^{\{i\}}\big)\prod_{j \in \mathbb I \setminus \{i\}}H^{\{j\}}.
\end{equation}
In Proposition \ref{Prop: gammiI Lp(ell2) bound} below, we establish
useful estimates for \eqref{eq:32}, which will serve as a substitute
for \cite[Lemma 5]{BourgainCubes}. In \cite{BourgainCubes}, Pisier's
theorem \cite{Pisier} on holomorphic semigroups played a crucial role;
here, we avoid its use by employing a direct martingale
argument. Applying Starr's \cite{Starr1966} $\sigma$-finite extension
of Rota's construction \cite{Rota}, we may factor each of the
operators $\prod_{j\in\mathbb I}H^{\{j\}}$ appearing in \eqref{eq:30}
through a conditional expectation acting on the $i$-th
coordinate. This observation, together with Stein's vector-valued
square function inequality for martingales \cite[Theorem 8,
p.\, 103]{SteinTopics}, allows us to establish an
$L^p(\mathbb R^d;\ell^2)$ square-function estimates for
$(\Pi_i^{\mathbb I}f)_{i\in\mathbb I}$ from \eqref{eq:32}.

\begin{Prop}[Square-function estimates] \label{Prop: gammiI Lp(ell2) bound} For every
$p \in (1,\infty)$, $\mathbb I \subseteq [d]$ and $f \in L^p(\R^d)$, we
have
\begin{equation}
\label{eq:27}
\big\| (\Pi_i^{\mathbb I} f)_{i \in \mathbb I} \big\|_{L^p(\mathbb R^d; \ell^2)} \lesssim_p \|f \|_{L^p(\mathbb R^d)}.
\end{equation}
The implicit constant in \eqref{eq:27} is independent of the dimension $d\in\mathbb Z_+$.
\end{Prop}
\begin{proof}
Let $T:=T_{\mathbb R}[h]$ be the Fourier multiplier operator on $\mathbb R$ with multiplier $h(\xi):=e^{-\pi\xi^2}$. Then $T$ is a doubly stochastic operator admitting the factorization $T=Q^*Q$, where $Q$ is the Fourier multiplier operator with multiplier $e^{-\pi\xi^2/2}$. Hence, Rota's theorem \cite{Rota}, together with Starr's extension \cite{Starr1966}, can be applied as described in \cite[Section 3.1]{MirekSteinZorinKranich2020}. Then there exist two contractions $\mathcal U:L^p(\mathbb R^d)\to L^p(\Omega^d)$
and $\mathcal S:L^p(\Omega^d)\to L^p(\mathbb R^d)$, together with a family
of pairwise commuting conditional expectations
$E_i:L^p(\Omega^d)\to L^p(\Omega^d)$ for $i\in[d]$, each acting on the
$i$-th coordinate, such that for every $\mathbb I\subseteq[d]$, we have
\begin{equation}
\label{eq: TS in terms of expected values}
H^{\mathbb I}=\prod_{i\in \mathbb I} H^{\{i\}}=\mathcal S \Big(\prod_{i\in \mathbb I} E_i\Big) \mathcal U.
\end{equation}
Using \eqref{eq: TS in terms of expected values} and the identity $\mathcal S\mathcal U=\operatorname{Id}$, we see that for every $i\in\mathbb I\subseteq[d]$, we have
\begin{equation} \label{eq: GammaiI in terms of expected
values} \Pi_i^{\mathbb I}= \mathcal S(\Id- E_i) \prod_{j \in \mathbb I \setminus \{i\}} E_j \mathcal U.
\end{equation}
Using \eqref{eq: GammaiI in terms of expected values} and the vector-valued contractivity of $\mathcal S$, it suffices to prove that for every $F\in L^p(\Omega^d)$, we have
\begin{align}
\label{eq:34}
\Big\|
\Big(
(\operatorname{Id}-E_i)
\prod_{j\in\mathbb I\setminus\{i\}}E_jF
\Big)_{i\in\mathbb I}
\Big\|_{L^p(\Omega^d;\ell^2)}
\lesssim_p
\|F\|_{L^p(\Omega^d)}.
\end{align}
Once \eqref{eq:34} is established, applying it with $F=\mathcal Uf$
and using the contractivity of $\mathcal U$, we obtain
\eqref{eq:27}. To prove \eqref{eq:34}, write
$\mathbb I=\{i_1,\ldots,i_k\}$ and define $F_0:=\operatorname{Id}$ and $F_m:=\prod_{l\in[m]}E_{i_l}$ for $m\in[k]$.
Since the operators $E_i$ are coordinate conditional expectations, $(F_m)_{0\le m\le k}$ is a reverse martingale.
Moreover, setting $D_m:=F_{m-1}-F_m$ and  $G_m:=\prod_{l\in[k]\setminus[m]}E_{i_l}$ for $m\in[k]$, and using commutativity of $E_i$, we obtain
\[
G_mD_m
=
(\operatorname{Id}-E_{i_m})
\prod_{j\in\mathbb I\setminus\{i_m\}}E_j.
\]
Since $(G_m)_{m\in[k]}$ is an increasing family of conditional expectation operators, combining Stein's vector-valued inequality for conditional expectations \cite[Theorem 8, p.103]{SteinTopics} with the square-function estimate for martingale differences yields 
\begin{align*}
\Big\|
\Big(
(\operatorname{Id}-E_i)
\prod_{j\in\mathbb I\setminus\{i\}}E_jF
\Big)_{i\in\mathbb I}
\Big\|_{L^p(\Omega^d;\ell^2)}
&=
\Big\|
\Big(\sum_{m\in[k]}|G_mD_mF|^2\Big)^{1/2}
\Big\|_{L^p(\Omega^d)}
\\
&\lesssim_p
\Big\|
\Big(\sum_{m\in[k]}|D_mF|^2\Big)^{1/2}
\Big\|_{L^p(\Omega^d)}
\lesssim_p
\|F\|_{L^p(\Omega^d)}.
\end{align*}
This completes the proof of \eqref{eq:34}, as required.
\end{proof}

\section{Fourier transform estimates}
\label{sec:fourier}
In this section, we assume that \(G\subseteq\mathbb R^d\) is an unconditional convex body in isotropic position and use the distributional estimates from Proposition \ref{BN} to establish, in Theorem \ref{Thm: multiplier exponential bound}, a new estimate for the multiplier \(m_G\) defined in \eqref{eq:2}. This estimate reveals an intrinsic product structure that will allow us to adapt Bourgain's arguments from \cite{BourgainCubes} to our setting.

\begin{Thm} \label{Thm: multiplier exponential bound} There exist
absolute constants $C, c>0$ independent of the dimension such that for
every unconditional convex body \(G\subseteq\mathbb R^d\) in isotropic
position and every $\xi \in \R^d$ one has
\[
|m_G(\xi)| \le C \exp\Big(-c \sum_{j\in[d]} \min\{1,\xi_j^2\} \Big).
\]
\end{Thm}

The proof of Theorem \ref{Thm: multiplier exponential bound} will follow  from Proposition \ref{Prop: Exp bound for mult over subset of frequencies} and Proposition \ref{Prop: Bound on mult in terms of inverses of frequencies}. A key ingredient in both propositions will be the distributional estimates from Proposition \ref{BN}. The proof of Proposition \ref{Prop: Exp bound for mult over subset of frequencies} will also rely on a convexity argument similar to that used in \cite[Lemma 2.6]{Discreteballs}.

\begin{Prop} \label{Prop: Exp bound for mult over subset of
frequencies} For any $A \ge 1$ there exist  absolute constants $C_A, c_A>0$
independent of the dimension such that for every unconditional convex body \(G\subseteq\mathbb R^d\) in isotropic
position if $\mathbb I \subseteq [d]$
and $\xi \in \R^d$ satisfies $|\xi_i| \le A$ for all $i\in\mathbb I$,
then we have
\[
|m_G(\xi)| \le C_A \exp \Big(- c_A \sum_{i \in \mathbb I} \xi_i^2 \Big).
\]
\end{Prop}
\begin{proof}
If $\mathbb I = \emptyset$, then the conclusion is trivial so we may assume that $\mathbb I \ne \emptyset$. 
We fix $\emptyset \ne \mathbb I\subseteq [d]$. Since $G$ is unconditional using representation \eqref{eq:12}, we have 
\begin{equation}
\label{eq:16}
|m_G(\xi)|\le \int_G \prod_{j\in\mathbb I} |\cos(2\pi \xi_j x_j)|\,dx.
\end{equation}
Let $\alpha \in (1/2,1)$ be a parameter which depends on $A$ and will be specified later, and fix
$u\in(0,(10A)^{-1})$, which may depend on $\alpha$.  Fix
$\mathbb J \subseteq \mathbb I$ with $|\mathbb J|=k$, and define 
\begin{align*}
U_1:=\{x\in G: |\{j \in \mathbb J : |x_j|\ge (10A)^{-1}\}| 
\ge \alpha k \}.
\end{align*}
Then by using inequality \eqref{eq:5} from Proposition \ref{BN} with $c=2/\sqrt{6}$, we may estimate
\begin{align}
\label{eq:13}
\lambda_d(U_1) \le \sum_{m= \lceil \alpha k\rceil}^k \binom{k}{m} e^{-c  \lceil \alpha k \rceil/(10A)}
\lesssim_A e^{-c_A'k},
\end{align}
for some $c_A'>0$,
where the last inequality holds for $\alpha \in (1/2,1)$ sufficiently close to $1$ in terms of $A$.
Similarly, define
\begin{align*}
U_2:=\{x\in G: |\{j \in \mathbb J : |x_j|\le u\}| 
\ge (1- \alpha)k/2 \}.
\end{align*}
Then by using  inequality \eqref{eq:4} from Proposition \ref{BN}, there exists a constant $C_{\rm DE}>0$ such that for fixed $\mathbb J$ as before, we have
\begin{align}
\label{eq:14}
\lambda_d(U_2)
 \le 2^k (2C_{\rm DE}\, u)^{(1- \alpha)k/2} \le e^{-k},
\end{align}
where the last inequality holds for $u$ sufficiently small in terms of $\alpha$ and $C_{\rm DE}$.

Now for $x\in G$ we let $\mathbb I(x):= \big\{j \in \mathbb I: u<|x_j|<(10A)^{-1} \big\}$, and we claim that 
for any fixed  $s_0>0$ there is a constant $c_{A, s_0}>0$ such that for any $\mathbb J \subseteq \mathbb I$, we have
\begin{align}
\label{eq:15}
\int_G e^{-s|\mathbb J \cap \mathbb I(x)|}\, dx \lesssim_A e^{-c_{A, s_0} s |\mathbb J|}
\end{align}
uniformly in $0<s<s_0$. To prove \eqref{eq:15} take $U:=U_1\cup U_2$, and note that
\begin{align*}
\int_{G\setminus U} e^{-s|\mathbb J \cap \mathbb I(x)|}\, dx \le e^{-s(1- \alpha)k/2},
\end{align*}
since $|\mathbb J \cap \mathbb I(x)|>(1- \alpha)k/2$ for $x\in G\setminus U$. Using  inequalities \eqref{eq:13} and \eqref{eq:14}, we obtain
\begin{align*}
\int_{U} e^{-s|\mathbb J \cap \mathbb I(x)|}\, dx \lesssim_A e^{-c_A''k},
\end{align*}
where $c_A'':=\min\{c_A', 1\}$. Taking $c_{A, s_0}:=\min\{c_A''/s_0, (1- \alpha)/2\}$ inequality \eqref{eq:15} follows.

We are now in a position to complete the proof of Proposition \ref{Prop: Exp bound for mult over subset of frequencies}. To this end, we select a random subset $\mathbb J\subseteq\mathbb I$. Let $(\Omega,\mathcal F,\mathbb P)$ be a finite probability space, where $\Omega:=2^{\mathbb I}$ is the power set of $\mathbb I$, $\mathcal F:=2^\Omega$ is the $\sigma$-algebra of all subsets of $\Omega$, and the probability measure $\mathbb P$ is defined by
\[
\mathbb P(\{\mathbb J\})
:=
\prod_{j\in\mathbb J}w_j
\prod_{j\in\mathbb I\setminus\mathbb J}(1-w_j),
\qquad \mathbb J\subseteq\mathbb I,
\]
where $w_j:= \xi_j^2/A^2$. The purpose of this construction is to ensure that the expected value $\mathbb E$ of $\Omega\ni \mathbb J\mapsto |\mathbb J\cap\mathbb I(x)|$ with respect to the probability measure $\mathbb P$ satisfies the following identity
\begin{align}
\label{eq:17}
\mathbb E|\mathbb J \cap \mathbb I(x)|
=
\sum_{j \in \mathbb I(x)}\mathbb P(\{\mathbb J : j\in\mathbb J\})=\sum_{j \in \mathbb I(x)} w_j.
\end{align}

Using \eqref{eq:16} and inequality  $|\cos(t)| \le e^{-t^2/2}$ for $|t| < \pi/2$, followed by the identity from \eqref{eq:17},  we may write
\begin{align*}
|m_G(\xi)| & \le \int_G \exp\Big(-2 \pi^2u^2 \sum_{j \in \mathbb I(x)} \xi_j^2\Big)\, dx
= \int_G \exp \Big(-2\pi^2u^2 A^2 \mathbb E|\mathbb J \cap \mathbb I(x)|\Big)\, dx \\
&\le \mathbb E \int_G \exp\Big( -2\pi^2u^2 A^2|\mathbb J \cap \mathbb I(x)| \Big)\, dx \lesssim_A \mathbb E  \exp\big( -\gamma_A |\mathbb J| \big).
\end{align*}
In the penultimate line, we applied Jensen's inequality to the convex function $f_s(w):=\exp(-sw)$ with $s=2\pi^2u^2A^2$, followed by inequality \eqref{eq:15} with $s_0=\pi^2/50$ and $\gamma_A=c_{A,s_0}s$. Since $1-t\le e^{-t}$, we may further estimate
\begin{align*}
\mathbb E  \exp\big( -\gamma_A |\mathbb J| \big)
=
\sum_{\mathbb J\subseteq\mathbb I}
\prod_{j\in\mathbb J}(w_je^{-\gamma_A})
\prod_{j\in\mathbb I\setminus\mathbb J}(1-w_j)\le
\exp\Big(
-(1-e^{-\gamma_A})\sum_{j\in\mathbb I}w_j
\Big).
\end{align*}
Combining the last two bounds, we obtain the desired bound with $c_A:=(1-e^{-\gamma_A})/A^2$.
\end{proof}

We now move to the second ingredient needed to establish Theorem \ref{Thm: multiplier exponential bound}. Note that in this proposition there is no upper bound restriction on $\xi_j$'s.
\begin{Prop} \label{Prop: Bound on mult in terms of inverses of frequencies}
There exists an absolute constant $C_0>0$ independent of the dimension such that for every unconditional convex body \(G\subseteq\mathbb R^d\) in isotropic
position if  $\mathbb I \subseteq [d]$  and $\xi \in \R^d $ satisfies $\xi_j \neq 0 $ for all $j \in \mathbb I$, then one has 
\begin{equation*}
|m_G(\xi)| \le \prod_{j \in \mathbb I} \bigg( \frac{2}{\pi} + \frac{C_0}{|\xi_j|} \bigg).
\end{equation*}
\end{Prop}
\begin{proof}
If $\mathbb I = \emptyset$, then the conclusion is trivial so we may assume that $\mathbb I \ne \emptyset$.
For $\lambda>0$ consider $(2 \lambda)^{-1}$-periodic function
$w_\lambda(t):=|\cos (2\pi \lambda t)|$. Then 
\begin{equation}
\label{eq: ws ine}
\int_{-s}^s w_\lambda(t) dt \le \frac{2}{\lambda} \int_0^{\lceil \lambda s \rceil} |\cos(2\pi t)| dt \le \frac{2\lceil \lambda s \rceil}{\lambda} \int_0^1 |\cos(2 \pi t)| dt \le \frac{4}{\pi} \big(s + \lambda^{-1}\big)
\end{equation}
for any $s>0$. Write $\mathbb I=\{i_1,\ldots,i_k\}$  and applying \eqref{eq: ws ine} successively to the variables $x_{i_{k}},\ldots,x_{i_1}$, we obtain
\begin{align*}
|m_G(\xi)|
\le
\left(\frac2\pi\right)^{|\mathbb I|}
\int_{\mathbb R^d}\mathds{1}_G(x)
\prod_{i\in\mathbb I}
\Big(dx_i+2{|\xi_i|^{-1}}\,d\delta_0(x_i)\Big)
\prod_{i\notin\mathbb I}dx_i.
\end{align*}
Expanding the product in the integrand and integrating, we obtain
\begin{align*}
|m_G(\xi)| \le \left(\frac{2}{\pi} \right)^{|\mathbb I|} \sum_{\mathbb J \subseteq \mathbb I} \lambda_{d-|\mathbb J|}\Big(\bigcap_{j \in \mathbb J}\{x \in G:  x_j=0\}\Big)  \prod_{i \in \mathbb J} \frac{2}{|\xi_i|}. 
\end{align*}
Using inequality \eqref{eq:4} from Proposition \ref{BN}, 
we obtain
\[
|m_G(\xi)|\le \left(\frac{2}{\pi} \right)^{|\mathbb I|} \sum_{\mathbb J \subseteq \mathbb I} \prod_{i \in \mathbb J} \frac{2C_{\rm DE}}{|\xi_i|} \le \prod_{i \in \mathbb I} \Big( \frac{2}{\pi} + \frac{2C_{\rm DE}}{|\xi_i|} \Big),
\]
where $C_{\rm DE}>0$ is the constant  as in Proposition \ref{BN}.
The proof follows with $C_0=2C_{\rm DE}$.
\end{proof}

We now are ready to prove Theorem  \ref{Thm: multiplier exponential bound}.
\begin{proof}[Proof of Theorem \ref{Thm: multiplier exponential bound}]
Pick $A\ge 1$ large enough so that $2/\pi +C_0/A<1$, now apply Proposition \ref{Prop: Exp bound for mult over subset of frequencies} with $\mathbb I= \{j \in [d]: |\xi_j| \le A\}$ and Proposition \ref{Prop: Bound on mult in terms of inverses of frequencies} to the complement of $\mathbb I$. Finally the conclusion follows from taking geometric mean of these two established upper bounds.
\end{proof}

\section{Boundedness of the operators $T^1_R$}
\label{sec: mult bounds}
Recall that, for every $R\in\mathbb R_+$, the operator $T_R$ is the Fourier multiplier operator defined in \eqref{eq:11}, with multiplier $|\xi|e^{-\pi|\xi|^2/R^2}m_G(\xi)$ for $\xi\in\mathbb R^d$, where $m_G$ is defined in \eqref{eq:2}. Having proved Theorem \ref{Thm: multiplier exponential bound} we are now ready to estimate $T_R^1$ defined in \eqref{eq:43}. For $u\in[0, 1/N]$, recall that
\begin{equation*}
T_R^1:=T_RS_{N,u}\qquad\text{ with }\qquad  S_{N,u}:= \sum_{n=0}^N (-1)^n \binom{N}{n} P_{n u},
\end{equation*}
where $P_{v}$ for $v\in [0, 1]$ are contractions defined in \eqref{eq:31}. 
Note that we then trivially have
\begin{equation} \label{eq: trivial RN,u bound on Lp}
\|S_{N,u}\|_{L^p(\mathbb R^d) \to L^p(\mathbb R^d)} \le 2^N, \qquad p\in [1, \infty].
\end{equation}

Denote by
\begin{equation*}
q_j(\xi):=1-e^{-\pi\xi_j^2}\ge0, \qquad Q(\xi):=\sum_{j\in[d]} q_j(\xi)\simeq 
\sum_{j \in [d]} \min\{1, \xi_j^2\}, \qquad \xi\in\mathbb R^d
\end{equation*}
the multiplier symbols corresponding to the operators
$\operatorname{Id}-H^{\{j\}}$ and their sum, respectively, where
$H^{\{j\}}$ is the heat operator defined in Section~\ref{ssec:heat}. Using Theorem \ref{Thm: multiplier exponential
bound}, we can bound the operators $T_R^1$ on $L^2(\mathbb R^d)$,
which will be crucial in the proof of Theorem \ref{thm: TR1} below.

\begin{Lem} \label{Lem: RNu L2 saving bound}
For every $N\in\mathbb{Z}_{+}$, $R\in \mathbb R_+$ and
$u\in[0, 1/N]$, we have
\begin{equation*}
\left\| T_R^1 f \right\|_{L^2(\mathbb R^d)} \lesssim_{N} Ru^{N} \| f\|_{L^2(\mathbb R^d)}.
\end{equation*}
The implicit constant depends only on $N$ and is independent of the dimension $d\in\mathbb Z_+$, the convex body $G\subseteq\mathbb R^d$, and the parameters $u$ and $R$.
\end{Lem}
\begin{proof} 
Let $p_v$ be the multiplier symbol of $P_v$, i.e.\
$p_v(\xi)=\prod_{j\in[d]} (1-vq_j(\xi))$ and denote by $s_{N,u}$ the
multiplier corresponding to the operator $S_{N,u}.$ Fix $\xi\in \R^d$ and
observe that  $s_{N,u}$ is, up to a sign, the $N$-th order
finite difference, namely $s_{N,u}(\xi)= \operatorname{Dif}^N_up_v(\xi)|_{v=0}$,
where
\[
\operatorname{Dif}_up_v(\xi):=p_v(\xi)-p_{v+u}(\xi)=-\int_0^u \frac{d}{ds}p_{v+s}(\xi)\,ds.
\]
Note that a repeated application of the fundamental theorem of calculus gives
\[
 s_{N,u}(\xi)=(-1)^N\int_{[0,u]^N}
\left.\frac{d^N}{dv^N}p_v(\xi)
\right|_{v=s_1+\cdots+s_N}
\,ds_1\cdots ds_N.
\]

Now, using the definition of $p_v(\xi)$ we have, for $v\le Nu\le 1$, that
\[
\frac{d^N}{dv^N}p_v(\xi)= (-1)^N N! \sum_{\substack{\mathbb J \subseteq [d], \\ |\mathbb J|=N}}
\prod_{j\notin \mathbb J}(1-vq_j)\prod_{j \in \mathbb J} q_j ( \xi),
\]
and, consequently, we obtain
\begin{equation} \label{eq: rN,u pointwise upper bound}
|s_{N,u}(\xi)|\leq u^N  N! \sum_{\substack{\mathbb J \subseteq [d], \\ |\mathbb J|=N}}  \prod_{j \in \mathbb J} q_j ( \xi) \le u^NQ(\xi)^N.
\end{equation}
By invoking Theorem \ref{Thm: multiplier exponential bound} and \eqref{eq: rN,u pointwise upper bound}, we obtain
\begin{equation*}
    |m_G(\xi)s_{N,u}(\xi)| \lesssim e^{-cQ(\xi)} u^N Q(\xi)^N \lesssim_N u^N. 
\end{equation*}
Recalling the definition of the operator $T_R$ and its multiplier $|\xi|e^{-\pi |\xi|^2/R^2}m_G(\xi)$,  we obtain
\begin{equation*}
|\xi|e^{-\pi |\xi|^2/R^2}|m_G(\xi)s_{N,u}(\xi)|  \lesssim_N R u^N, 
\end{equation*}
and an application of Plancherel's theorem completes the proof.
\end{proof}

Before completing the proof of \eqref{eq: TR1}, we need only one more ingredient, which we state as a lemma for future reference.
\begin{Lem}
\label{lem: bd of xi exp(-xi^2)}
For $q\in(1,\infty)$ and $R\in\mathbb R_+$, the operator $B_R$
corresponding to the multiplier
$|\xi|e^{-\pi|\xi|^2/R^2}$ satisfies
\[
\|B_R\|_{L^q(\mathbb R^d)\to L^q(\mathbb R^d)}
\lesssim_q R.
\]
The implicit constant depends only on $q$ and is independent of $d\in\mathbb Z_+$ and
the parameter $R$.
\end{Lem}

\begin{proof}
Observe that the multiplier  $a_R(\xi):=\pi|\xi|^2R^{-2}$ for
$\xi\in\mathbb R^d$ corresponds to the operator
$A_R:=-(4\pi R^2)^{-1}\Delta_{\mathbb R^d}$, so that
$(e^{-tA_R})_{t\in\mathbb R_+}$ is a rescaled heat semigroup on
$\mathbb R^d$. In particular, it is a symmetric contraction semigroup
in the sense of Cowling \cite{Cowling}. Moreover, the function
$\varphi(z):=z^{1/2}e^{-z}$ is holomorphic in the right half-plane
$\{z\in\mathbb C:\operatorname{Re}z>0\}$ and bounded in every proper
subsector of this half-plane.  Thus, by \cite[Theorem 3]{Cowling}, for
every $q\in(1,\infty)$, we have
\[
\sup_{R>0}
\|T_{\mathbb R^d}[\varphi(a_R)]f\|_{L^q(\mathbb R^d)}
\lesssim_q \|f\|_{L^q(\mathbb R^d)},
\]
with a constant independent of the dimension
$d\in\mathbb Z_+$. Since $B_R = \pi^{-1/2}RT_{\mathbb R^d}[\varphi(a_R)]$ the proof of Lemma \ref{lem: bd of xi exp(-xi^2)} readily follows and the implicit constant is independent of the dimension.
\end{proof}

Now we are ready to establish the main result of this section.
\begin{Thm}
\label{thm: TR1}
For every  $p\in(1, 2)$,  $N\in \mathbb{Z}_{+}$, and  for every  $R\in\mathbb R_+$ and
$u\in[0, 1/N]$ satisfying $R u^{N(p-1)/2}\le 1$, we have
\[
\|T_R^1\|_{L^p(\mathbb R^d)\to L^p(\mathbb R^d)}\lesssim_{N, p}1.
\]
The implicit constant depends only on $N$ and $p$ and is independent of the dimension $d\in\mathbb Z_+$, the convex body $G\subseteq\mathbb R^d$, and the parameters $u$ and $R$.
\end{Thm}

\begin{proof}
Fix $p\in(1, 2)$ and take $q\in(1, 2)$ sufficiently close to $1$ and
such that $1<q<p<2$, then we can write
$\frac1p=\frac{1-\theta}{2}+\frac{\theta}{q}$ with
$\theta:=\frac{q(2-p)}{p(2-q)}$.  Interpolating the bounds from Lemma
\ref{Lem: RNu L2 saving bound} and Lemma \ref{lem: bd of xi
exp(-xi^2)} combined with inequality \eqref{eq: trivial RN,u bound on
Lp}, we see that, for $p\in(1, 2)$, we have
\[
\|T_R^1\|_{L^p(\mathbb R^d)\to L^p(\mathbb R^d)}\lesssim_{N, p} (Ru^N)^{1-\theta}(2^NR)^\theta\lesssim_{N, p} R u^{N(p-1)/2},
\]
where the last follows from the fact that $q$ can be taken sufficiently close to $1$ so that $1-\theta>\frac{p-1}{2}$,
and Theorem \ref{thm: TR1} follows, since $R u^{N(p-1)/2}\le 1$. 
\end{proof}

\section{Boundary square-function estimates and preparation for bounding $T_R^2$}
\label{sec: bound sq fun}
In view of Theorem \ref{thm: TR1} from the previous section, it remains to estimate $T_R^2:=T_R-T_R^1$. This is more involved, and a crucial ingredient will be the boundary square-function estimate established in Theorem \ref{Thm: Smoothed Lq(ell2) boundary estimate}, which is an analogue of \cite[Lemma 9]{BourgainCubes}. The main goal of this section is to prove this theorem. We begin by introducing the necessary notation and terminology.

Following \cite[Section 3]{BourgainCubes} for $t_0 \in (0,1]$, we will use one dimensional $L^1$-normalized kernels 
\begin{equation} \label{eq: defn of varphi}
\varphi_{t_0}(s):= t_0^{-1} \varphi(s/t_0), \qquad \text{ where } \qquad    \varphi(s):= \frac{\sqrt{2}}{\pi(1+s^4)}.
\end{equation}
 Using \eqref{eq: defn of varphi}, we define the convolution operators $L_i$ acting in the $i$-th coordinate by
\[
L_i f(x):=\int_{\R} f(x-se_i)\varphi_{t_0}(s)\,ds,
\qquad i\in[d],
\]
for every measurable function $f:\R^d\to\C$ for which the integral is well-defined.

Moreover for $\mathbb I \subseteq [d]$ and $i \in \mathbb I$, we write 
\[
L_{\mathbb I}:= \prod_{j \in \mathbb I} L_j,\qquad \text{ and } \qquad  L_{\mathbb I}^{(i)}:=L_{\mathbb I \setminus \{i\}}= \prod_{j\in \mathbb I \setminus \{i\}} L_j.
\]
Recalling that $\mu_{i,R}=\partial_i(\mathds{1}_G*H_{1/R})$ for $i\in[d]$, see \eqref{eq:28}, we now state the main result of this section, which is the following square-function estimate.
\begin{Thm} \label{Thm: Smoothed Lq(ell2) boundary estimate}
For every $q\in (1,  \infty)$, every $\mathbb I \subseteq [d]$, $t_0\in(0, 1]$ and $R \in [1, \infty)$, we have 
\[
\left\|\big( \mu_{i,R} \ast L_{\mathbb I}^{(i)} f_i\big)_{i \in \mathbb I} \right\|_{L^q(\mathbb R^d; \ell^2)} \lesssim_q \big(t_0^{-1} \log (2R)\big)^{1/2} \left\| \left( f_i \right)_{i \in \mathbb I} \right\|_{L^q(\mathbb R^d; \ell^2)}.
\]
The implicit constant depends only on $q$ and is independent of the dimension $d \in  \mathbb Z_+$, the
convex body $G \subseteq \R^d$, and the parameters  $R$ and $t_0$.
\end{Thm}
Theorem \ref{Thm: Smoothed Lq(ell2) boundary estimate} is our analogue of \cite[Lemma 9]{BourgainCubes}. Its proof will occupy the bulk of this section. We begin with some geometric preliminaries that will establish useful properties of measures on hyperplane sections. For $i\in[d]$, write $G_i:=G \cap e_i^{\perp}$ and for every $z \in G_i$ we define the function $g_i : G_i \to \R_{\ge 0}$ by the formula 
\[
g_i(z):= \max\{s \ge0: z+se_i \in G\},
\]
the above quantity is well-defined due to compactness of $G$.
Note that with the above definition, by convexity and unconditionality of \(G\), we have 
\begin{align} \label{id:2009}
\big\{ s \in \R: z+se_i \in G \big\}= [-g_i(z),g_i(z)],\quad \text{ and } \quad 2 \int_{G_i} g_i(z) dz=1.
\end{align}
Moreover, by Bobkov--Nazarov \cite{BobkovNazarov}, we have  the following dimension-free bounds
\begin{align}
\label{eq:20}
\frac1{\sqrt6}
\le
\lambda_{d-1}(G_i)=\lambda_{d-1}(G\cap e_i^\perp)
\le
\sqrt{\pi e}.
\end{align}
Due to convexity of $G$ one can see that $g_i$ is a concave
function. In subsequent part of this section we shall need the
following consequence of the Brunn--Minkowski inequality \cite[Theorem 4.1]{Gardner}.
\begin{Lem} \label{Lem: bounds involving aiz} For every $h \in (0,1]$,
we have
\begin{equation} \label{eq: ai <h bound z in Di}
\lambda_{d-1}\big(\{z \in G_i: g_i(z)<h \}\big) \lesssim   \lambda_{d-1}(G_i)^2\, h \simeq h,
\end{equation}
\begin{equation} \label{eq: ai<h bound z in G}
\lambda_{d}\big(\{x \in G: g_i(x_{\{i\}^c})<h \}\big) \lesssim  \lambda_{d-1}(G_i)^2\, h^2 \simeq h^2.
\end{equation}
Moreover, for any $\beta \in [0,1)$, we have
\begin{gather*}
\int_{G_i} \min\{g_i(z),1\}^{-\beta} dz \lesssim_\beta 1,\\
\int_{G_i \cap \{g_i \ge h\}} \min\{g_i(z),1\}^{-1} dz \lesssim \log(2/h).
\end{gather*}
The implicit constants may depend only on $\beta$ and are independent
of the dimension $d \in \mathbb Z_+$, the convex body
$G \subseteq \R^d$, and the parameter $h$.
\end{Lem}
\begin{proof}
For $s \ge 0$, we introduce  the set $A_s:=\{z \in G_i: g_i(z) \ge s\}$, and define
\begin{equation*}
p(s):= \lambda_{d-1}(G_i)^{-1}\lambda_{d-1}(A_s)\in[0, 1].
\end{equation*}
By  the Brunn--Minkowski inequality \cite[Theorem 4.1]{Gardner}, we obtain that  $p(s)$ is a log-concave function.  If
$h >\big(4\lambda_{d-1}(G_i)\big)^{-1}$ then inequality \eqref{eq: ai <h bound z in Di} follows, so we may assume that $h \le \big(4\lambda_{d-1}(G_i)\big)^{-1}$. 
This forces $p(h)>0$.
Note that
\begin{equation}
\label{eq:19}
\lambda_{d-1}(G_i)^{-1}\lambda_{d-1}\big(\{z \in G_i: g_i(z)<h \}\big)= 1-p(h),
\end{equation}
and if $p(h)=1$ then inequality \eqref{eq: ai <h bound z in Di} also follows. So we may assume that  $p(h) \in (0,1)$. By log-concavity of $p(s)$ and $p(0)=1$ for any
$s \ge h$, we have 
\[
p(h) \ge p(s)^{h/s}p(0)^{1-h/s}= p(s)^{h/s},
\]
and consequently $ p(s) \le p(h)^{s/h}$.
Using this bound and \eqref{id:2009}, we may write
\begin{align*}
\frac{1}{2\lambda_{d-1}(G_i)}
&= \int_0^\infty p(s) ds \le h + \int_h^\infty p(s) ds \\
&\le h + \int_h^\infty p(h)^{s/h} ds 
=
h - \frac{h p(h)}{\log p(h)} 
\le \frac{1}{4\lambda_{d-1}(G_i)} - \frac{h}{\log p(h)},
\end{align*}
which gives that $- \log p(h)\le 4 \lambda_{d-1}(G_i) h$. Since $1-p(h)\le -\log p(h)$, inserting these two bounds into \eqref{eq:19}, we obtain \eqref{eq: ai <h bound z in Di}.
To establish \eqref{eq: ai<h bound z in G}, we observe 
\begin{align*}
\lambda_d\big(\{x \in G: g_i(x_{\{i\}^c})<h \}\big)\le 2h \lambda_{d-1}\big(\{z \in G_i: g_i(z)<h \}\big) \lesssim \lambda_{d-1}(G_i)^2 h^2,
\end{align*}
where the first identity follows from Fubini's theorem, and the last
inequality follows from \eqref{eq: ai <h bound z in Di}.

Finally, the last two inequalities in the lemma follow from inequality \eqref{eq: ai <h bound z in Di} by a simple dyadic decomposition. This completes the proof of the lemma.
\end{proof}

For every $i\in[d]$, we define a finite signed measure $\nu_i$ and a finite positive measure $\sigma_i$, both supported on $\partial G$, by
\begin{align*}
\int_{\partial G}\psi\,d\nu_i
&:=
\int_{G_i}
\big[\psi(z-g_i(z)e_i)-\psi(z+g_i(z)e_i)\big]\,dz,\\
\int_{\partial G}\psi\,d\sigma_i
&:=
\int_{G_i}
\big[\psi(z-g_i(z)e_i)+\psi(z+g_i(z)e_i)\big]\,dz,
\end{align*}
for every bounded Borel measurable function $\psi:\mathbb R^d\to\mathbb C$.

By Fubini's theorem and the fundamental theorem of calculus, for every $\psi\in C_c^1(\mathbb R^d)$, we have 
\begin{align*}
\langle\partial_i\mathds{1}_G,\psi\rangle
&=-\int_G\partial_i\psi(x)\,dx
=-\int_{G_i}\int_{-g_i(z)}^{g_i(z)}
\partial_i\psi(z+se_i)\,ds\,dz
=\int_{\partial G}\psi\,d\nu_i.
\end{align*}
Consequently, $\partial_i\mathds{1}_G$ is a finite signed measure and $\nu_i=\partial_i\mathds{1}_G$.
Moreover, by the definitions of $\nu_i$ and $\sigma_i$, we have $|\nu_i|\le\sigma_i$ and $\sigma_i(\mathbb R^d)
=2\lambda_{d-1}(G_i)\lesssim1,
$
where the last inequality follows from \eqref{eq:20}.
We further  split these measure as follows
\begin{align*}
\int_{\partial G} \psi \ d \nu_i^{< h}&:= \int_{G_i\cap\{g_i<h\}} \big[\psi(z-g_i(z)e_i)-\psi(z+g_i(z)e_i) \big] dz, \\
\int_{\partial G} \psi \ d \sigma_i^{< h}&:= \int_{G_i\cap\{g_i<h\}} \big[\psi(z-g_i(z)e_i)+\psi(z+g_i(z)e_i) \big] dz, \\
\int_{\partial G} \psi \ d \nu_i^{\ge  h}&:= \int_{G_i\cap\{g_i \ge h\}} \big[\psi(z-g_i(z)e_i)-\psi(z+g_i(z)e_i) \big] dz, \\
\int_{\partial G} \psi \ d \sigma_i^{ \ge h}&:= \int_{G_i\cap\{g_i\ge h\}} \big[\psi(z-g_i(z)e_i)+\psi(z+g_i(z)e_i) \big] dz.
\end{align*}

The following elementary lemma will be crucial in the proof of Corollary \ref{Cor: application of Bourgains double summation lemma}, as it allows us to handle the contribution coming from $\nu_i^{\ge h}$.
\begin{Lem} 
For every $h, t_0 \in (0,1]$,  $r \in [2, \infty)$,  $i \in [d]$ and every $f \in L^r(\R^d)$, we have
\begin{equation}
\label{eq: getting rid of boundary measure using L_i}
L_i|f*\nu_i^{\ge h}|^r (x) 
\lesssim_r
t_0^{-1}D_r(h) L_i(|f|^r \ast \mathds{1}_G) (x),
\end{equation}
for a.a.\ $x \in \mathbb{R}^{d}$, where $D_r(h):=\log(2/h) \mathds{1}_{r=2} +\mathds{1}_{r>2}$.
The implicit constant depends only on $r$ and is independent
of the dimension $d \in \mathbb Z_+$, the convex body
$G \subseteq \R^d$, and  $h$ and $t_0$.
\end{Lem}

\begin{proof}
Using the density argument we may assume that $f \in C_{c}^{\infty}(\mathbb{R}^{d})$.
 For $z \in G_i$ let
$w_i(z):=\min\{g_i(z),1\}$.  Since $|\nu_i^{\ge h}|\le \sigma_i^{\ge h}$,
note that
\begin{align}
\label{eq: nui>h ast f pointwise bound}
\begin{split}
|f \ast \nu_i^{\ge h} f(x)|^r
 \lesssim_r \sum_{\varepsilon\in\{-1, 1\}}
\Big( \int_{G_i \cap \{g_i \ge h\}} |f(x-z+\varepsilon g_i(z)e_i)| dz \Big)^r.
\end{split}
\end{align}
Writing $1=w_i(z)^{1/r}w_i(z)^{-1/r}$, absorbing the factor $w_i(z)^{1/r}$ into $|f(x-z+ \varepsilon g_i(z)e_i)|$, and applying H\"older's inequality, we obtain
\begin{align*}
\Big( \int_{G_i \cap \{g_i \ge h\}} |f(x-z+\varepsilon g_i(z)e_i)| dz \Big)^r
\lesssim_{r} D_r(h) 
\int_{G_i \cap \{g_i \ge h\}} |f(x-z+\varepsilon g_i(z)e_i)|^r w_i(z) dz,
\end{align*}
since by  Lemma \ref{Lem: bounds involving aiz}, we have $\big( \int_{G_i \cap \{g_i \ge h\}} w_i(z)^{-1/(r-1)} dz \big)^{r-1}\lesssim_{r} D_r(h)^{r-1} = D_r(h)$.

By multiple changes of variables and applications of Fubini's theorem, we obtain
\begin{align*}
L_i &\Big( \int_{G_i \cap \{g_i \ge h\}} |f(x-z+\varepsilon g_i(z)e_i)|^r  w_i(z) dz \Big)\\
&\le t_0^{-1} \int_{G_i \cap \{g_i \ge h\}}  \int_\R |f(x-ye_i-z)|^r \varphi_{t_0}\big(y+\varepsilon g_i(z)\big) \min\{g_i(z),t_0\} dy dz \\
&\lesssim t_0^{-1} \int_{G_i \cap \{g_i \ge h\}}  \int_\R |f(x-ye_i-z)|^r  \int_{-g_i(z)}^{g_i(z)} \varphi_{t_0}\big(y-s\big)  ds dy dz \\
&=t_0^{-1} \int_{\R} \varphi_{t_0}\big(y\big) \int_{G} |f(x-ye_i-u)|^r du dy= t_0^{-1} L_i (|f|^r \ast \mathds{1}_G)(x).
\end{align*}
The passage from the first to the second line follows from the definition of $L_i$ and the observation that $w_i(z)=\min\{g_i(z),1\}\le t_0^{-1}\min\{g_i(z),t_0\}$ for $t_0\in(0,1]$, whereas the passage from the second to the third line follows from the estimate
\[
\varphi_{t_0}\big(y+\varepsilon g_i(z)\big)\min\{g_i(z),t_0\}
\lesssim
\int_{-g_i(z)}^{g_i(z)}\varphi_{t_0}(y-s)\,ds,
\]
which follows by integrating over an interval of length $\min\{g_i(z),t_0\}$ adjacent to $-\varepsilon g_i(z)$ and using the simple numerical inequality $\varphi_{t_0}(u)\le 100\varphi_{t_0}(u+v),$
which holds for every $u,v\in\mathbb R$ satisfying $|v|\le t_0$.
By positivity of $L_i$ and \eqref{eq: nui>h ast f pointwise bound}, we obtain \eqref{eq: getting rid of boundary measure using L_i} as desired.
\end{proof}
We will use the following variant of \cite[Lemma 7]{BourgainCubes} due to Bourgain.
\begin{Lem}[Variant of {\cite[Lemma 7]{BourgainCubes}}] \label{Lem: Bourgains double summation}
Let $k\in\mathbb N$  and  $p=2^k$ then for any set $\mathbb I \subseteq [d]$ and nonnegative functions $h_{i} \in L^p(\R^d)$, $i \in \mathbb I$, we have 
\begin{equation*}
\Big\| \sum_{i \in \mathbb I} L_{\mathbb I}^{(i)} h_i \Big\|_{L^p(\mathbb R^d)} \lesssim_p
\sum_{s=0}^{k-1} \Big\| 
L_{\mathbb I} \Big( \sum_{i \in \mathbb I} h_i^{2^s} \Big)
\Big\|_{L^{p/2^s}(\mathbb R^d)}^{1/2^s}+ \Big( \sum_{i \in \mathbb I} \|h_i\|_{L^p(\mathbb R^d)}^p \Big)^{1/p}.
\end{equation*}
The implicit constant depends only on $p$ and is independent
of the dimension $d \in \mathbb Z_+$.
\end{Lem}
Originally, \cite[Lemma 7]{BourgainCubes} is stated only for $\mathbb I=[d]$. Nevertheless, without loss of generality, one may assume that $\mathbb I=[n]$ for some $n\in[d]$, and Lemma \ref{Lem: Bourgains double summation} follows easily from \cite[Lemma 7]{BourgainCubes}. We can now deduce the following corollary.
\begin{Cor} \label{Cor: application of Bourgains double summation lemma}
For every set $\mathbb I \subseteq [d]$, $t_0 \in (0,1]$, $q \in [2,\infty)$ and $(f_i)_{i \in \mathbb I} \in L^q (\mathbb R^d; \ell^2)$, we have 
\begin{equation} \label{eq: Li bound between Lq(ell2)}
\big\|\big(L_{\mathbb I}^{(i)}f_i\big)_{i \in \mathbb I}\big\|_{L^q (\mathbb R^d; \ell^2)}
\lesssim_q \big\|(f_i)_{i \in \mathbb I}\big\|_{L^q (\mathbb R^d; \ell^2)} .
\end{equation}
Moreover, for every $h \in (0,1]$, the following holds 
\begin{equation} \label{eq: nu>h combined wiht Li Lq(ell2) bound}
\Big\|\big(\nu_i^{\ge h} \ast L_{\mathbb I}^{(i)}f_i\big)_{i \in \mathbb I}\Big\|_{L^q (\mathbb R^d; \ell^2)}
\lesssim_q \big(t_0^{-1} \log(2/h)\big)^{1/2}\big\|(f_i)_{i \in \mathbb I}\big\|_{L^q (\mathbb R^d; \ell^2)}.  
\end{equation}
In particular, for $R\in[1, \infty)$, one also has
\begin{equation} \label{eq: nu>h combined wiht Li Lq(ell2) bound with Gaussian convolution added}
\Big\|\big(\nu_i^{\ge h} \ast L_{\mathbb I}^{(i)}(f_i \ast H_{1/R})\big)_{i \in \mathbb I}\Big\|_{L^q (\mathbb R^d; \ell^2)}
\lesssim_q \big(t_0^{-1} \log(2/h)\big)^{1/2}\big\|(f_i)_{i \in \mathbb I}\big\|_{L^q (\mathbb R^d; \ell^2)}.  
\end{equation}
The implicit constants in \eqref{eq: Li bound between Lq(ell2)}, \eqref{eq: nu>h combined wiht Li Lq(ell2) bound}, and \eqref{eq: nu>h combined wiht Li Lq(ell2) bound with Gaussian convolution added} depend only on $q$ and are independent
of the dimension $d \in \mathbb Z_+$, the convex body
$G \subseteq \R^d$, and the parameters $h$, $t_0$ and $R$.
\end{Cor}
\begin{proof}
To prove \eqref{eq: Li bound between Lq(ell2)}, by interpolation it suffices to consider only dyadic exponents $q\ge2$. Applying Lemma \ref{Lem: Bourgains double summation} with $h_i=|f_i|^2$ and $p=q/2$, together with the pointwise bound $|L_{\mathbb I}^{(i)}f_i|^2\le L_{\mathbb I}^{(i)}|f_i|^2$, Minkowski's inequality, and the fact that $L_{\mathbb I}$ is a contraction on $L^q(\mathbb R^d)$, we obtain
\begin{align*}
\big\|\big(L_{\mathbb I}^{(i)}f_i\big)_{i \in \mathbb I}\big\|_{L^q (\mathbb R^d; \ell^2)}^2
\le  \Big\| \sum_{i \in \mathbb I} L_{\mathbb I}^{(i)}|f_i|^2 \Big\|_{L^{q/2}(\mathbb R^d)} 
 \lesssim_q \left\|(f_i)_{i \in \mathbb I} \right\|_{L^q(\mathbb R^d; \ell^2)}^2.
\end{align*}

We now prove \eqref{eq: nu>h combined wiht Li Lq(ell2) bound}. 
By the density argument we may assume that $f \in C_{c}^{\infty}(\mathbb{R}^{d})$.
Further, by
interpolation, it suffices to consider only dyadic exponents
$q\ge 2$. Let $h_i:=\nu_i^{\ge h}\ast f_i$.
Using the
identity
$\nu_i^{\ge h}\ast L_{\mathbb I}^{(i)}f_i =L_{\mathbb I}^{(i)}h_i$
and applying Lemma \ref{Lem: Bourgains double summation} with $p=q/2$ and $|h_i|^2$ instead of $h_{i}$, we
obtain
\begin{align*}
\Big\|\big(\nu_i^{\ge h} \ast L_{\mathbb I}^{(i)}f_i\big)_{i \in \mathbb I}\Big\|_{L^q (\mathbb R^d; \ell^2)}^2
\lesssim_q
\sum_{s=0}^{\log_2(q) - 2} \Big\| 
L_{\mathbb I} \Big( \sum_{i \in \mathbb I} |h_i|^{2^{s+1}} \Big)
\Big\|_{L^{q/2^{s+1}}(\mathbb R^d)}^{1/2^s}+ \Big( \sum_{i \in \mathbb I} \big\|h_i\big\|_{L^{q}(\mathbb R^d)}^{q} \Big)^{2/q}.
\end{align*}
Since $|\nu_i^{\ge h}|(\mathbb R^d)\lesssim 1$ we have
$\|h_i \|_{L^q(\mathbb  R^d)} \lesssim \|f_i \|_{L^q(\mathbb  R^d)}$. Combining this with $\|(f_i)_{i\in\mathbb I}\|_{L^q(\mathbb  R^d;\ell^q)} \le \|(f_i)_{i\in \mathbb I}\|_{L^q(\mathbb  R^d; \ell^2)} $, we see that the second term is bounded by $\| (f_i)_{i \in I} \|_{L^q(\mathbb  R^d; \ell^2)}^{2}$. For the first term, we apply $L_{\mathbb I}^{(i)}$ to \eqref{eq: getting rid of boundary measure using L_i} with $r=2^{s+1}$ and sum over $i\in\mathbb I$ to obtain
\begin{equation*}
L_{\mathbb I} \Big( \sum_{i\in \mathbb  I} |h_i|^{2^{s+1}} \Big)
\lesssim t_0^{-1}D_{2^{s+1}}(h) \Big[ L_{\mathbb I} \Big( \sum_{i\in \mathbb I} |f_i|^{2^{s+1}} \Big) \Big] \ast \mathds{1}_G.
\end{equation*}
Using this estimate, Young's convolution inequality, and the contractivity of $L_{\mathbb I}$, we obtain
\begin{equation*}
\Big\| 
L_{\mathbb I} \Big( \sum_{i \in \mathbb I} |h_i|^{2^{s+1}} \Big)
\Big\|_{L^{q/2^{s+1}}(\mathbb R^d)}^{1/2^s} \lesssim \big(t_0^{-1}D_{2^{s+1}}(h)\big)^{1/2^{s}} \big\| 
(f_i)_{i \in \mathbb I} 
\big\|_{L^q(\mathbb R^d; \ell^{2^{s+1}})}^2.
\end{equation*}
Summing the above over $s \in \{0, \ldots, \log_2(q)-2 \}$ and using
$\big\| (f_i)_{i \in \mathbb I} \big\|_{L^q(\mathbb R^d; \ell^{2^{s+1}})}\le \big\| (f_i)_{i \in \mathbb I} \big\|_{L^q(\mathbb R^d; \ell^{2})}$
inequality \eqref{eq: nu>h combined wiht Li Lq(ell2) bound} follows.
Inequality \eqref{eq: nu>h combined wiht Li Lq(ell2) bound} also implies \eqref{eq: nu>h combined wiht Li Lq(ell2) bound with Gaussian convolution added}, which completes the proof.
\end{proof}

In order to complete the proof of Theorem \ref{Thm: Smoothed Lq(ell2) boundary estimate} we are left with controlling the contribution coming from $\nu_i^{ < h}$. For this purpose we will need the following lemma.

\begin{Lem}
\label{Lem: Gaussian derivative convolution Lq(ell2) estimate}
For any $q \in [2,\infty)$, $R \in [1, \infty)$, $h, t_{0} \in (0,1]$,  $\mathbb I\subseteq [d]$ and every 
$f \in L^q(\R^d)$, we have
\begin{equation}
\label{eq:24}
\Big\| \big( \nu_i^{<h} \ast H_{1/R} \ast L_{\mathbb I}^{(i)}f\big)_{i \in \mathbb I} \Big\|_{L^q(\mathbb R^d; \ell^2)}
\lesssim_q R h \|f \|_{L^q(\mathbb R^d)}.
\end{equation}
The implicit constant depends only on $q$ and is independent
of the dimension $d \in \mathbb Z_+$, the convex body
$G \subseteq \R^d$, and the parameters $h, t_{0}$ and $R$.
\end{Lem}
\begin{proof}
We begin by proving that if $b_i\in L^2(G)$ for any $i \in \mathbb I$, then for every $q\in[2,\infty)$, $R\in[1,\infty)$, and $f\in L^q(\mathbb R^d)$, we have
\begin{equation}
\label{eq:21}
\left\| \left(
(b_i \mathds{1}_G) \ast \partial_i H_{1/R} \ast f
\right)_{i \in [d]} \right\|_{L^q(\mathbb R^d; \ell^2)}
\lesssim 
R  \max_{i \in \mathbb I} \|b_i\|_{L^2(G)} 
\|f\|_{L^q(\mathbb R^d)}.
\end{equation}
By duality, there exist measurable functions $a_i:\mathbb R^d\to\mathbb C$ for $i\in[d]$, such that
\begin{align}
\label{eq:35}
\sup_{x\in\mathbb R^d}\|(a_i(x))_{i\in[d]}\|_{\ell^2}\le1,
\end{align}
and the $q$-th power of the left-hand side of \eqref{eq:21} is equal to
\begin{equation}
\label{eq:22}
\int_{\R^d} \Big| \int_{\R^d} \int_{\R^d} f(x-y-z) \sum_{i\in[d]} a_i(x)\partial_iH_{1/R}(z) b_i(y) \mathds{1}_G(y) \, dy dz \Big|^q dx.
\end{equation}
By the Cauchy--Schwarz inequality, the integral in \eqref{eq:22} is dominated by the following integral
\begin{align}
\label{eq:23}
&\int_{\R^d} F(x)^{q/2}K(x)^{q/2}dx,
\end{align}
where $F(x):=|f|^2*H_{1/R}*\mathds{1}_G(x)$, and 
\begin{align*}
K(x):=\int_{\R^d} \int_{\R^d} \Big|\sum_{i=1}^d a_i(x)\frac{\partial_iH_{1/R}(z)}{H_{1/R}(z)} b_i(y) \Big|^2 H_{1/R}(z)  \mathds{1}_G(y) dzdy.
\end{align*}
Note that for every $x \in \R^d$, by $\|b_i\|_{L^2(G)}\le\delta$ and  \eqref{eq:35}, we have 
\begin{align*}
   K(x) 
    & = \sum_{i\in [d]} |a_i(x)|^2\int_{G} |b_i(y)|^2 dy\int_{\R^d} 4\pi^2 z_i^2  R^{d+4} e^{-\pi R^2 |z|^2} dz \\
    &\le \max_{i \in \mathbb I} \|b_i\|_{L^2(G)}^2 4 \pi^2 R^5 \int_{\R} x^2 e^{-\pi R^2x^2} dx 
    \simeq R^2 \max_{i \in \mathbb I} \|b_i\|_{L^2(G)}^2.
\end{align*}
The above inequality combined with \eqref{eq:22} and \eqref{eq:23} gives us
\begin{align*}
\left\| \left(
\partial_i H_{1/R} \ast (b_i \mathds{1}_G) \ast f
\right)_{i \in [d]} \right\|_{L^q(\mathbb R^d; \ell^2)}^q
& \lesssim 
R^q \max_{i \in \mathbb I} \|b_i\|_{L^2(G)}^q \big\||f|^2*H_{1/R}*\mathds{1}_G\big\|_{L^{q/2}(\mathbb R^d)}^{q/2} \\
& \le
R^q \max_{i \in \mathbb I} \|b_i\|_{L^2(G)}^q \|f\|_{L^{q}(\mathbb R^d)}^{q},
\end{align*}
which concludes the proof of \eqref{eq:21}. 

We now prove \eqref{eq:24}.
Define $b_i(y):=\mathds{1}_{\{x\in G:g_i(x_{\{i\}^c})<h\}}(y)$, and note that, by the definition of $\nu_i^{<h}$, the fundamental theorem of calculus, and estimate \eqref{eq: ai<h bound z in G}, we have $\nu_i^{<h}= \partial_i(b_i \mathds{1}_G)$ in the distribution sense, and $\|b_i\|_{L^2(G)}\lesssim h$. Thus, using the identity $\nu_i^{<h}\ast H_{1/R}=(b_i\mathds{1}_G)\ast\partial_i H_{1/R}$ and inequality \eqref{eq:21}, we obtain
\begin{equation*}
\Big\| \big( \nu_i^{<h} \ast H_{1/R} \ast f\big)_{i \in \mathbb I} \Big\|_{L^q(\mathbb R^d; \ell^2)} \lesssim_q R h \|f \|_{L^q(\mathbb R^d)}.
\end{equation*}
Combining this with \eqref{eq: Li bound between Lq(ell2)} 
yields  \eqref{eq:24}.
\end{proof}

We are finally ready to prove Theorem \ref{Thm: Smoothed Lq(ell2) boundary estimate}, which is very short.

\begin{proof}[Proof of Theorem \ref{Thm: Smoothed Lq(ell2) boundary estimate}]
First consider $q \ge 2$. Recalling that $\mu_{i,R}=\partial_i(\mathds{1}_G*H_{1/R})$, see Section~\ref{ssec:heat}, and using $\nu_i=\partial_i\mathds{1}_G$, we decompose
\[
\mu_{i,R}= \nu_i^{ \ge h} \ast H_{1/R} + \nu_i^{<h} \ast H_{1/R}.
\]
Then by inequality \eqref{eq: nu>h combined wiht Li Lq(ell2) bound
with Gaussian convolution added} from Corollary \ref{Cor: application
of Bourgains double summation lemma} and vector-valued version of Lemma \ref{Lem: Gaussian
derivative convolution Lq(ell2) estimate} obtained by applying Lemma~\ref{Lem: Lq to Lq(ell2) bound boosted to Lq(ell2) to Lq(ell2)} with $B_{i} f = \nu_i^{<h} \ast H_{1/R} \ast L_{\mathbb I}^{(i)} f$, we readily obtain
\begin{equation*}
\Big\|\big( \mu_{i,R} \ast L_{\mathbb I}^{(i)} f_i\big)_{i \in \mathbb I} \Big\|_{L^q(\mathbb R^d; \ell^2)} \lesssim_q \Big(\big(t_0^{-1} \log (2/h) \big)^{1/2} + Rh\Big) \big\| ( f_i )_{i \in \mathbb I} \big\|_{L^q(\mathbb R^d; \ell^2)}.
\end{equation*}
We choose $h=R^{-1}$ to obtain the desired conclusion for $q\ge2$. For $q\in(1,2)$, the conclusion follows by duality, using the fact that $\big( \mu_{i,R} \ast L_{\mathbb I}^{(i)} \big)_{i \in \mathbb I}^*=-\big( \mu_{i,R} \ast L_{\mathbb I}^{(i)} \big)_{i \in \mathbb I}.$
\end{proof}

\section{Boundedness of the operators $T^2_R$ and proofs of the main results}
The goal of this section is to prove Theorem \ref{thm: main conv bod} and deduce Theorem \ref{thm: main log conc} as a corollary. The proof of Theorem \ref{thm: main conv bod} will rely on Lemma \ref{Lem: mui TI and mui GammaiI}, which will be deduced from the boundary square function estimate established in Theorem \ref{Thm: Smoothed Lq(ell2) boundary estimate}.
\begin{Lem} \label{Lem: mui TI and mui GammaiI} For every
$\mathbb I \subseteq [d]$, $t_0 \in (0, 1]$, $q \in [2,\infty)$, and 
$R \in [1,\infty)$ and for every $f\in L^q(\mathbb R^d)$, we have
\begin{equation}
\label{eq: muiR composed with TI Lq(ell2) bound}
\big\| (\mu_{i,R} \ast H^{\mathbb I} f)_{i \in \mathbb I} \big\|_{L^q(\mathbb R^d; \ell^2)}
\lesssim_q \|f \|_{L^q(\mathbb R^d)}.
\end{equation}
\begin{equation} \label{eq: muiR composed with GammaiI Lq(ell2)
bound} \big\| (\mu_{i,R} \ast \Pi_i^{\mathbb I} f)_{i \in \mathbb I} \big\|_{L^q(\mathbb R^d; \ell^2)}
\lesssim_q \left[ \big(t_0^{-1}\log(2R)\big)^{1/2}+ t_0^{2/(q-1)} \|T_R\|_{L^{q}(\mathbb R^d)\to L^{q}(\mathbb R^d)} \right] \|f \|_{L^q(\mathbb R^d)}.
\end{equation}
The implicit constants in \eqref{eq: muiR composed with TI Lq(ell2) bound} and \eqref{eq: muiR composed with GammaiI Lq(ell2) bound}
depend only on $q$ and are independent
of the dimension $d \in \mathbb Z_+$, the convex body
$G \subseteq \R^d$, and the parameters $t_0$ and $R$.
\end{Lem}
\begin{proof} For notational convenience, we may assume without loss of generality that $\mathbb I=[m]\subseteq[d]$ and decompose $\R^d$ as $\R^m\times\R^{d-m}$. For $(x,y)\in\R^m\times\R^{d-m}$ and $f:\R^d\to\C$, let $f_y(x):=f(x,y)$.

We begin with the proof of inequality \eqref{eq: muiR composed with TI Lq(ell2) bound}. Recalling that $\widehat{\mu_{i,R}}(\xi)=2\pi {\bm i}\xi_i\widehat{K_R}(\xi)$ and the definitions of the Riesz transform $R_{\R^m}:L^q(\R^m)\to L^q(\R^m;\ell^2([m]))$ and the Laplacian $\Delta_{\R^m}$ on $\R^m$ from Section \ref{sec:not}, and arguing as in \eqref{eq:29}, we can write
\begin{align*}
\big(\mu_{i,R}*H^{\mathbb I}f(x,y)\big)_{i\in\mathbb I}=
 R_{\mathbb R^m}
\left(
(-\Delta_{\mathbb R^m})^{1/2}
e^{\Delta_{\mathbb R^m}/(4\pi)}
\right)
(f*K_R)_y(x).
\end{align*}

After invoking dimension-free estimates for the vector of Riesz transform ${R}_{\R^m}$ from \cite{Stein} for $q \in [2,\infty)$, and applying Lemma \ref{lem: bd of xi exp(-xi^2)} (with $R=1$), we obtain
\begin{align*}
\frac{1}{2\pi}\left\| \big(\mu_{i,R} \ast H^{\mathbb I} f(x, y) \big)_{i \in \mathbb I} \right\|_{L^q(\R^d;\ell^2)}^q &= \int_{\R^{d-m}}  \left\| {R}_{\R^m} \big( (-\Delta_{\R^m})^{1/2} e^{\Delta_{\R^m}} \big)(f \ast K_R)_{y} \right\|_{{L^q(\R^m;\ell^2)}}^qdy \\
& \lesssim_q \int_{\R^{d-m}}  \left\|\big( (-\Delta_{\R^m})^{1/2} e^{\Delta_{\R^m}} \big)(f \ast K_R)_{y} \right\|_{{L^q(\R^m)}}^q dy\\
&= \| f \ast K_R \|_{L^q(\R^d)} \le \|f \|_{L^q(\R^d)}.
\end{align*}
This concludes the proof of \eqref{eq: muiR composed with TI Lq(ell2)
bound}.

To prove \eqref{eq: muiR composed with GammaiI Lq(ell2) bound} we decompose $\operatorname{Id}=L_{\mathbb I}^{(i)}+ (\operatorname{Id}-L_{\mathbb I}^{(i)})$, which leads to 
\begin{align}
\label{eq:25}
\begin{split}
\big\| (\mu_{i,R} \ast \Pi_i^{\mathbb I} f)_{i \in \mathbb I} \big\|_{L^q(\mathbb R^d; \ell^2)}
\le &\Big\| (\mu_{i,R} \ast L_{\mathbb I}^{(i)}\Pi_i^{\mathbb I} f)_{i \in \mathbb I} \Big\|_{L^q(\mathbb R^d; \ell^2)}\\
+  &\Big\| \big(\mu_{i,R} \ast \big(\operatorname{Id}-L_{\mathbb I}^{(i)}\big)\Pi_i^{\mathbb I} f\big)_{i \in \mathbb I} \Big\|_{L^q(\mathbb R^d;  \ell^2)}.
\end{split}
\end{align}

For the first term in \eqref{eq:25} by Theorem \ref{Thm: Smoothed
Lq(ell2) boundary estimate} and Proposition \ref{Prop: gammiI Lp(ell2)
bound}, we have
\begin{equation}
\label{eq: muiR LIi GammaiI Lq(ell2) bound}
\Big\| (\mu_{i,R} \ast L_{\mathbb I}^{(i)}\Pi_i^{\mathbb I} f)_{i \in \mathbb I} \Big\|_{L^q(\mathbb R^d; \ell^2)}
\lesssim_q \big(t_0^{-1} \log (2R)\big)^{1/2} \|f \|_{L^q(\mathbb R^d)}.
\end{equation}
It remains to treat the second term in \eqref{eq:25}.
Define $\Lambda_{\mathbb I}: L^q(\mathbb R^d) \to L^q(\mathbb R^d; \ell^2)$ by the formula
\begin{equation*}
\Lambda_{\mathbb I} f:= \left( \Pi_i^{\mathbb I}(\operatorname{Id}-L_{\mathbb I}^{(i)})f \right)_{i \in \mathbb I}.
\end{equation*}
First, note that for every $q \in [2, \infty)$ by combining \eqref{eq:
Li bound between Lq(ell2)} with Proposition \ref{Prop: gammiI Lp(ell2)
bound}, we obtain
\begin{equation} \label{eq: EI trivial Lq bound}
    \left\| \Lambda_{\mathbb I} \right\|_{L^q(\mathbb R^d) \to L^q(\mathbb R^d; \ell^2)} \lesssim_q 1.
\end{equation}
Recall the definition of $\varphi$ from \eqref{eq: defn of varphi},
and note that the multiplier corresponding to the operator
$\operatorname{Id}-L_{\mathbb I}^{(i)}$ satisfies the following bound
\begin{equation*}
\Big| 1- \prod_{j \in \mathbb I \setminus \{i\}} \widehat{\varphi}(t_0 \xi_j) \Big|
\le  \sum_{j \in \mathbb I \setminus \{i\}} \left| 1- \widehat{\varphi}(t_0 \xi_j) \right|
\lesssim t_0^2 U_i(\xi),
\end{equation*}
where $U_i(\xi):= \sum_{j \in \mathbb I \setminus \{i \}} \xi_j^2$ for $i\in \mathbb I$.
Therefore, recalling the definition of $\Pi_i^{\mathbb I}$ from \eqref{eq:32} and that $q_j(\xi)=1-e^{-\pi\xi_j^2}$, we see that the square of the $\ell^2(\mathbb I)$-norm of the multiplier of $\Lambda_{\mathbb I}$ is bounded by a constant multiple of the following quantity
\begin{align*}
t_0^4 \sum_{i \in \mathbb I} q_i^2 e^{-2\pi U_i(\xi)} U_i(\xi)^2
&\lesssim t_0^4 \sum_{i \in \mathbb I} (1-e^{-\pi \xi^2_i}) \prod_{j \in \mathbb I \setminus \{i\}} e^{-\pi\xi_j^2} \le  t_0^4.
\end{align*}
The calculation above shows that $\|\Lambda_{\mathbb I} \|_{L^2(\mathbb R^d) \to L^2(\mathbb R^d; \ell^2)} \lesssim t_0^2$,
and hence by interpolation with \eqref{eq: EI trivial Lq bound}, for the exponent $2q$ in place of $q$, one obtains
\begin{equation*}
\|\Lambda_{\mathbb I} \|_{L^q(\mathbb R^d) \to L^q(\mathbb R^d; \ell^2)} \lesssim_q t_0^{2/(q-1)}.
\end{equation*}
Now, using  Lemma \ref{Lem: Lq to Lq(ell2) bound boosted to Lq(ell2) to Lq(ell2)} this may be extented to the vector valued inequality
\begin{equation*}
\|\Lambda_{\mathbb I} \|_{L^q(\mathbb R^d; \ell^2) \to L^q(\mathbb R^d; \ell^2)} \lesssim_q t_0^{2/(q-1)}.
\end{equation*}
The above bound combined with inequalities \eqref{eq:25} and \eqref{eq: muiR LIi GammaiI
Lq(ell2) bound} leads to
\begin{align*}
\left\| (\mu_{i,R} \ast \Pi_i^{\mathbb I} f)_{i \in \mathbb I} \right\|_{L^q(\mathbb R^d; \ell^2)}
&\lesssim_q \big(t_0^{-1} \log (2R)\big)^{1/2} \|f \|_{L^q(\mathbb R^d)}+ t_0^{2/(q-1)}\left\| (\mu_{i,R}* f)_{i \in [d]} \right\|_{L^q(\mathbb R^d; \ell^2)}.
\end{align*}
Since $\mu_{i,R}*f=2\pi R^{\{i\}}(T_Rf)$, applying once again the dimension-free estimates for the vector-valued Riesz transform $R_{\R^m}$ from \cite{Stein}, for $q\in[2,\infty)$, we obtain \eqref{eq: muiR composed with GammaiI Lq(ell2) bound} as desired.
\end{proof}
Expressing $P_v$ as a combination of $H^{\mathbb I}$ and $\Pi_i^{\mathbb I}$ for various choices of $i\in\mathbb I\subseteq[d]$, we obtain estimate \eqref{eq:26} in the corollary below.
\begin{Cor} \label{Cor: VR Pv Lq(ell2) bound} For every $p\in(1, 2)$,
$R \in [1, \infty)$, and  $t_0, v \in (0,1]$, we have
\begin{equation}
\label{eq:26}
\left\| T_R P_v \right\|_{L^p(\mathbb R^d)\to L^p(\mathbb R^d)}
\lesssim_p v^{-1} \left[\big(t_0^{-1}\log(2R)\big)^{1/2}+t_0^{2/(p'-1)}  \|T_R\|_{L^p(\mathbb R^d)\to L^p(\mathbb R^d)}\right].
\end{equation}
Here $p':=p/(p-1)$ denotes the dual exponent of $p\in(1, 2)$, and the
implicit constant depends only on $p$ and is independent of the
dimension $d \in \mathbb Z_+$, the convex body $G \subseteq \R^d$, and
the parameters $t_0, v$ and $R$.
\end{Cor}

\begin{proof}
By duality it suffices to establish inequality \eqref{eq:26} for every
$q=p'\in[2,\infty)$. Recall that ${\bm\mu}_R f=(\mu_{i,R}\ast f)_{i\in[d]}$. Then, by the properties of the Riesz transforms, we have $T_RP_vf=\frac1{2\pi}\sum_{i\in[d]}(R^{\{i\}})^*(\mu_{i,R}\ast P_vf)$.
Thus, by the dimension-free bounds for the vector of Riesz transforms \cite{Stein}, it suffices to prove that for every $R\in[1,\infty)$ and $v\in(0,1]$, we have
\begin{equation*}
\left\| {\bm \mu}_R P_v \right\|_{L^q(\mathbb R^d) \to L^q(\mathbb R^d; \ell^2)}
\lesssim_q v^{-1} \left[\big(t_0^{-1}\log(2R)\big)^{1/2}+t_0^{2/(q-1)}  \|T_R\|_{L^{q}(\mathbb R^d)\to L^{q}(\mathbb R^d)}\right].
\end{equation*}

As in the proof of Proposition \ref{Prop: Exp bound for mult over
subset of frequencies}, we define a finite probability space
$(\Omega,\mathcal F,\mathbb P)$, where $\Omega:=2^{[d]}$ is the power
set of $[d]$, $\mathcal F:=2^\Omega$ is the $\sigma$-algebra of all
subsets of $\Omega$, and the probability measure $\mathbb P$ is
defined by
$\mathbb P(\{\mathbb J\}) := v^{|\mathbb J|} (1-v)^{d-|\mathbb J|}$ for every $\mathbb J\subseteq[d]$.
Denoting by $\mathbb E$ the expectation with respect to the probability measure $\mathbb P$, we have $\mathbb E H^{\mathbb I}=P_v$. Hence
\[
{\bm \mu}_RP_vf=  \E \big(\mu_{i,R} \ast H^{\mathbb I} f\big)_{i \in [d]}.
\]

Note that for every $i \in [d]$, we have
\begin{align*}
\mathbb E [ \mathds{1}_{i \in \mathbb I} H^{\mathbb I}]&=vH^{\{i\}} \prod_{j \in[d]\setminus\{i\}} \big((1-v)\Id+v H^{\{j\}}\big),\\
\mathbb E[\mathds{1}_{i \in \mathbb I} \Pi_i^{\mathbb I}]&=v (\Id-H^{\{i\}}) \prod_{j \in[d]\setminus\{i\}}\big((1-v)\Id+vH^{\{j\}} \big).
\end{align*}
Therefore, $\mathbb E [ \mathds{1}_{i \in \mathbb I} H^{\mathbb I}]+(1-v)\mathbb E[\mathds{1}_{i \in \mathbb I} \Pi_i^{\mathbb I}]=v \mathbb E H^{\mathbb I}=vP_v$, and we obtain
\begin{equation*}
{\bm\mu}_RP_vf= v^{-1} \mathbb E \Big(\mathds{1}_{i \in \mathbb I} \big( \mu_{i,R} \ast H^{\mathbb I} f+ (1-v) \mu_{i,R} \ast \Pi_i^{\mathbb I} f \big) \Big)_{i \in [d]}.
\end{equation*}
Now, using this identity followed by  Minkowski's inequality and Lemma \ref{Lem: mui TI and mui GammaiI}, we obtain
\begin{align*}
\left\| {\bm\mu}_RP_vf \right\|_{L^q(\R^d;\ell^2)} &\le v^{-1} \mathbb E \Big\|\Big(  \mu_{i,R} \ast H^{\mathbb I} f+ (1-v) \mu_{i,R} \ast \Pi_i^{\mathbb I} f  \Big)_{i \in \mathbb I}\Big\|_{L^q(\R^d;\ell^2)} \\
&\lesssim_q v^{-1} \left[\big(t_0^{-1}\log(2R)\big)^{1/2}+t_0^{2/(q-1)}  \|T_R\|_{L^{q}(\mathbb R^d)\to L^{q}(\mathbb R^d)}\right]\|f \|_{L^q(\mathbb R^q)},
\end{align*}
which concludes the proof.
\end{proof}

We are now ready to estimate the operator $T_R^2$ defined in \eqref{eq:43} and, in view of the decomposition from \eqref{eq:44} and Theorem~\ref{thm: TR1}, complete the proof of Theorem~\ref{thm: main conv bod}.

\begin{proof}[Proof of Theorem \ref{thm: main conv bod}]
We fix $p\in(1, 2)$ and $\varepsilon\in(0, 1)$.
Recalling the definitions of $T_R^1$ and $T_R^2$ in \eqref{eq:43} and the decomposition $T_R=T_R^1+T_R^2$ in \eqref{eq:44}, we have
\[
T_R^2:= \sum_{n\in[N]} (-1)^{n+1} \binom{N}{n}T_R P_{n u}.
\]
For $R\in[1, \infty)$, we now pick two parameters $u:=R^{-\varepsilon/2}$, and $t_0:= R^{-\varepsilon(p'-1)/2}$,
and take an integer $N:=N(p,\varepsilon)\in\mathbb Z_+$ so large that
$R u^{N(p-1)/2}\le 1$.  Hence the assumption of Theorem \ref{thm:
TR1} holds. Using this theorem together with Corollary \ref{Cor:
VR Pv Lq(ell2) bound} with $v^{-1}\lesssim_N R^{\varepsilon/2}$, we obtain
\[
\|T_R\|_{L^p(\mathbb R^d)\to L^p(\mathbb R^d)}\lesssim_{p,N} 1+\big(R^{\varepsilon+ \varepsilon(p'-1)/2}\log(2R)\big)^{1/2} +R^{-\varepsilon/2} \|T_R\|_{L^p(\mathbb R^d)\to L^p(\mathbb R^d)}.
\]

Now, if $R\ge C_{p,N}$ is large enough in terms of $p$ and $N$ then a bootstrap argument essentially gives the desired bound $\|T_R\|_{L^p(\mathbb R^d)\to L^p(\mathbb R^d)}\lesssim R^{\varepsilon p'}$ and it only remains to replace $\varepsilon$ by $\varepsilon/p'$. On the other hand, in the case when $R\le C_{p,N},$ then Lemma \ref{lem: bd of xi exp(-xi^2)} implies that $\|T_R\|_{L^p(\mathbb R^d)\to L^p(\mathbb R^d)}\lesssim_{p} R \lesssim_{p,N} 1$. Therefore the proof of Theorem \ref{thm: main conv bod} is completed.
\end{proof}


\begin{thebibliography}{99}

\bibitem{AldazCube}
J. M. Aldaz.
\href{https://doi.org/10.4007/annals.2011.173.2.10}
{\emph{The weak type $(1,1)$ bounds for the maximal function
associated to cubes grow to infinity with the dimension.}}
Ann. of Math. (2) 173 (2011), no. 2, 1013--1023.

\bibitem{BobkovNazarov}
S.G. Bobkov, F.L. Nazarov (2003). \emph{On Convex Bodies and Log-Concave Probability Measures with Unconditional Basis.} In: Milman, V.D., Schechtman, G. (eds) Geometric Aspects of Functional Analysis. Lecture Notes in Mathematics, vol 1807. Springer, Berlin, Heidelberg. \url{https://doi.org/10.1007/978-3-540-36428-3_6}

\bibitem{Bourgain convex bodies}
J.~Bourgain,
\emph{On high dimensional maximal functions associated to convex bodies},
Amer. J. Math. \textbf{108} (1986), no.~6, 1467--1476,
\url{https://doi.org/10.2307/2374532}.

\bibitem{BourgainLp}
J. Bourgain,
\emph{On the $L^p$-bounds for maximal functions associated to convex bodies in $\mathbb R^n$,}
Israel J. Math.\ 54, 257--265 (1986).
\url{https://doi.org/10.1007/BF02764955}



\bibitem{BourgainCubes}
J. Bourgain,
\emph{On the Hardy-Littlewood maximal function for the cube,} Isr. J. Math. 203, 275–293 (2014). \url{https://doi.org/10.1007/s11856-014-1059-2}

\bibitem{BMSWsurvey}
J. Bourgain, M. Mirek, E. M. Stein, B. Wr\'obel,
\emph{On the Hardy--Littlewood maximal functions in high dimensions:
continuous and discrete perspective},
in: Geometric Aspects of Harmonic Analysis,
P. Ciatti and A. Martini (eds.),
Springer INdAM Ser. \textbf{45},
Springer, Cham, 2021, 107--148.
\url{https://doi.org/10.1007/978-3-030-72058-2_3}.





\bibitem{Discreteballs} J. Bourgain, M. Mirek, E. Stein and B. Wróbel,
\emph{On Discrete Hardy--Littlewood Maximal Functions over the Balls in {$\mathbb{Z}^d$}: dimension-free estimates},
Geometric Aspects of Functional Analysis. Lecture Notes in Mathematics 2256, Springer, 2020, pages 127--169.

\bibitem{Borell}
C.~Borell,
\emph{Convex measures on locally convex spaces,}
Ark. Mat.\ 12, 239--252 (1974).
\url{https://doi.org/10.1007/BF02384761}

\bibitem{BrascampLieb}
H.~J.~Brascamp and E.~H.~Lieb,
\emph{On extensions of the Brunn--Minkowski and
Pr\'ekopa--Leindler theorems, including inequalities
for log concave functions, and with an application
to the diffusion equation,}
J. Funct. Anal.\ 22, 366--389 (1976).
\url{https://doi.org/10.1016/0022-1236(76)90004-5}


\bibitem{Carbery}
A. Carbery,
\emph{An almost-orthogonality principle with applications to maximal functions associated to convex bodies,}
Bull. Amer. Math. Soc. (N.S.)\ 14 (2), 269--273 (1986).
\url{https://doi.org/10.1090/S0273-0979-1986-15436-4}

\bibitem{Cowling}
M.~G. Cowling,
\emph{Harmonic analysis on semigroups,}
Ann. of Math.\ (2) 117, 267--283 (1983).
\url{https://doi.org/10.2307/2007077}


\bibitem{DGM}
L. Deleaval, O. Gu\'edon, B. Maurey,
\emph{Dimension free bounds for the Hardy--Littlewood maximal operator associated to convex sets},
Ann. Fac. Sci. Toulouse Math. (6) \textbf{27} (2018), no. 1, 1--198.
\url{https://doi.org/10.5802/afst.1567}.



\bibitem{Gardner}
R.~J.~Gardner,
\emph{The Brunn--Minkowski inequality,}
Bull. Amer. Math. Soc.\ 39, 355--405 (2002).
\url{https://doi.org/10.1090/S0273-0979-02-00941-2}



\bibitem{MirekSteinZorinKranich2020}
M.~Mirek, E.~M. Stein and P.~Zorin-Kranich,
\emph{Jump inequalities via real interpolation,}
Math. Ann. 376, 797--819 (2020).
\url{https://doi.org/10.1007/s00208-019-01889-2}

\bibitem{Muller}
D. M\"uller
\emph{A geometric bound for maximal functions associated to convex bodies,}
Pacific J. Math.\ 142 (2), 297--312 (1990). \url{https://msp.org/pjm/1990/142-2/pjm-v142-n2-p07-p.pdf}


\bibitem{NT}
P. Nayar and T. Tkocz,
\emph{On a Loomis--Whitney type inequality for
permutationally invariant unconditional convex bodies},
Geometric Aspects of Functional Analysis,
Lecture Notes in Math. \textbf{2050} (2012), 327--333.
\url{https://doi.org/10.1007/978-3-642-29849-3_19}.

\bibitem{NaorTao}
A. Naor and T. Tao,
\emph{Random martingales and localization of maximal inequalities,}
J. Funct. Anal.\ 259 (3), 731--779 (2010).
\url{https://doi.org/10.1016/j.jfa.2009.12.009}

\bibitem{Pisier}
G. Pisier,
\emph{Holomorphic semi-groups and the geometry of Banach spaces,}
Ann. of Math.\ (2) 115, 375--392 (1982).
\url{https://doi.org/10.2307/1971396}

\bibitem{Rota}
G.-C.~Rota,
\emph{An ``Alternierende Verfahren'' for general positive operators,}
Bull. Amer. Math. Soc.\ 68, 95--102 (1962).
\url{https://doi.org/10.1090/S0002-9904-1962-10737-X}

\bibitem{Sommer}
F. Sommer,
\emph{Dimension free $L^p$-bounds of maximal functions associated to products of Euclidean balls},
arXiv:1703.07728 (2018).
\url{https://arxiv.org/abs/1703.07728}.

\bibitem{Sommermaster}
F. Sommer, \emph{On \(L^p\)-bounds for the maximal operator associated to the cube}, Master's thesis, Kiel, 2015.
\url{https://www.math.uni-kiel.de/analysis/de/sommer/masterarbeit}

\bibitem{Starr1966}
N.~Starr,
\emph{Operator limit theorems,}
Trans. Amer. Math. Soc. 121, 90--115 (1966).
\url{https://doi.org/10.1090/S0002-9947-1966-0190757-4}.

\bibitem{Stein87}
E. M. Stein.
\emph{Problems in harmonic analysis related to curvature and oscillatory integrals.}
Proceedings of the International Congress of Mathematicians
(Berkeley, Calif., 1986), Vol. 1,
Amer. Math. Soc., Providence, RI, 1987, pp. 196--221.

\bibitem{SteinStromberg}
E.~M. Stein and J.-O. Str\"omberg,
\emph{Behavior of maximal functions in $\mathbb R^n$ for large $n$,}
Ark. Mat.\ 21, 259--269 (1983).
\url{https://doi.org/10.1007/BF02384314}

\bibitem{Stein}
E.~M. Stein,
\emph{Some results in harmonic analysis in $\mathbb R^n$, for $n\to\infty$,}
Bull. Amer. Math. Soc. (N.S.)\ 9 (1), 71--73 (1983).
\url{https://doi.org/10.1090/S0273-0979-1983-15112-1}

\bibitem{SteinZygmund}
E.~M. Stein,
\emph{The development of square functions in the work of A. Zygmund,}
Bull. Amer. Math. Soc.\ (N.S.) 7, 359--376 (1982).
\url{https://doi.org/10.1090/S0273-0979-1982-15040-6}

\bibitem{SteinTopics}
E.~M. Stein,
\emph{Topics in Harmonic Analysis Related to the Littlewood--Paley Theory,}
Annals of Mathematics Studies, no.~63,
Princeton University Press, Princeton, NJ, 1970.
\url{https://www.jstor.org/stable/j.ctt1bgzbcx}











\end{thebibliography}
\end{document}